\documentclass[a4paper,10pt,reqno]{amsart}

\usepackage[english]{babel}
\usepackage[utf8]{inputenc}
\usepackage{amsmath,amssymb,amsfonts,amsthm,amscd}
\usepackage{color}
\usepackage{graphicx}
	\graphicspath{ {./Figures/} }
\usepackage{enumitem}
\usepackage{tikz}
\usepackage[colorlinks=true,linkcolor=blue,citecolor=blue,urlcolor=blue]{hyperref}
	\setlist[itemize]{topsep=0.2em, itemsep=0.2em, leftmargin=2em}
	\setlist[enumerate]{topsep=0.2em, itemsep=0.2em, leftmargin=2em}
	\setlist[description]{topsep=0.2em, itemsep=0.2em, leftmargin=2em}

\newcommand{\Z}{\mathbb{Z}}

\newcommand{\R}{\mathbb{R}}
\newcommand{\C}{\mathbb{C}}
\newcommand{\D}{\mathbb{D}}
\newcommand{\df}{\mathrm{d}}

\newcommand{\h}{\mathbb{H}}
\newcommand{\s}{\mathbb{S}}
\newcommand{\E}{\mathbb{E}}
\renewcommand{\L}{\mathbb{L}}

\newcommand{\Nil}{\mathrm{Nil}_3}
\newcommand{\Sol}{\mathrm{Sol}_3}
\newcommand{\PSL}{\widetilde{\mathrm{SL}}_2(\mathbb{R})}
\newcommand{\SL}{\mathrm{SL}_2(\mathbb{R})}
\newcommand{\AdS}{\widetilde{\mathbb{H}}{}^3_1}
\newcommand{\Hq}{\mathbb{H}^3_1}
\newcommand{\Mcyl}{M_{\mathrm{cyl}}}
\newcommand{\Mbcv}{M_{\mathrm{bcv}}}
\newcommand{\Mp}{M_{\mathrm{p}}}
\newcommand{\gcyl}{g_{\mathrm{cyl}}}
\newcommand{\gbcv}{g_{\mathrm{bcv}}}
\newcommand{\gp}{g_{\mathrm{p}}}
\newcommand{\Iso}{\mathrm{Iso}}

\DeclareMathOperator{\Imag}{Im}

\newtheorem{theorem}{Theorem}[section]
\newtheorem{proposition}[theorem]{Proposition}
\newtheorem{corollary}[theorem]{Corollary}
\newtheorem{lemma}[theorem]{Lemma}

\theoremstyle{definition}

\theoremstyle{remark}
\newtheorem{remark}[theorem]{Remark}

\numberwithin{equation}{section}
\title{Entire minimal graphs in $\mathrm{Sol}_3$ via anti-de Sitter geometry}
\date{}

\author{Andrea Del Prete}
\address{Departamento de Geometría y Topología, Universidad de Granada, Spain}
\email{adel@ugr.es}

\author{José M.\ Manzano}
\address{Departamento de Matemáticas, Universidad de Jaén, Spain}
\email{jmprego@ujaen.es}

\author{José S.\ Santiago}
\address{Departamento de Matemáticas, Universidad de Jaén, Spain}
\email{jssantia@ujaen.es}

\thanks{Research supported by MCIN/AEI/10.13039/501100011033 grant no.\ PID2025-174972NB-I00.}



\begin{document}

\begin{abstract}
We construct a large family of entire minimal graphs in the homogeneous space $\mathrm{Sol}_3$ by means of a conformal duality between minimal graphs in $\mathrm{Sol}_3$ and spacelike maximal graphs in the Poincaré model of the anti-de Sitter space. The theory of Wan and Au provides, for each holomorphic quadratic differential on $\mathbb{C}$ or on the unit disk (non-zero in the parabolic case), a family of entire minimal graphs in $\mathrm{Sol}_3$ that generically depends on three parameters. These parameters account for the isometries of the anti-de Sitter space that are not inherited by $\mathrm{Sol}_3$, and non-equivalent differentials give rise to non-congruent graphs. We also show that every minimal graph in $\mathrm{Sol}_3$ carries an analytic harmonic map into the hyperbolic plane, given in terms of the graph and its dual, whose holomorphic quadratic differential coincides, up to a constant factor, with that of Daniel and Mira. Finally, we show that parabolic entire minimal graphs with non-zero polynomial quadratic differential are determined by their asymptotic boundary, and we provide several explicit examples, including some that do not arise from this construction.
\end{abstract}

\maketitle

\section{Introduction}\label{sec:intro}

The classical theorem of Bernstein~\cite{Bernstein} states that the only entire minimal graphs in Euclidean space $\R^3$ are planes. Its Lorentzian counterpart, due to Calabi~\cite{Calabi} (see also Cheng and Yau~\cite{CY} in higher dimension), asserts that the only entire maximal graphs in Lorentz--Minkowski space $\L^3$ are spacelike planes. As a matter of fact, Calabi's argument relies on a duality between minimal graphs in $\R^3$ and maximal graphs in $\L^3$ that follows from a clever use of the Poincaré lemma, since both equations can be written in divergence form. 

The situation is rather different in the Heisenberg group $\Nil$, where Fernández and Mira~\cite{FM09} classified the entire minimal graphs by means of holomorphic quadratic differentials: for each such differential $Q$ on the complex plane $\C$ or on the unit disk $\D$ (with $Q\not\equiv 0$ in the parabolic case), there is a generically $2$-parameter family of entire minimal graphs in $\Nil$ whose Abresch--Rosenberg differential is $Q$. Their approach relies on the harmonicity of the Gauss map of minimal surfaces in $\Nil$ discovered by Daniel~\cite{Dan11} (see also~\cite{DH09}), and on the theory of harmonic maps into the hyperbolic plane developed by Wan~\cite{Wan} and Au and Wan~\cite{AW}, which shows that every such differential $Q$ is the Hopf differential of the Gauss map of an entire spacelike $\frac12$-graph in $\L^3$, unique up to ambient isometries. Similar ideas were exploited by Fernández and Mira~\cite{FM07} for entire $\frac12$-graphs (that is, with critical mean curvature) in $\h^2\times\R$, and by Daniel, Fernández and Mira~\cite{DFM} in $\PSL$, where a harmonic Gauss map for $\frac12$-surfaces was introduced. The second author~\cite{Man19} gave an elementary proof of the classification in $\Nil$ based on the extension of Calabi's duality found by Lee~\cite{Lee11} between minimal graphs in $\Nil$ and spacelike graphs with constant mean curvature $\frac12$ in $\L^3$. From this viewpoint, the $2$-parameter family of entire minimal graphs in $\Nil$ sharing the same Abresch--Rosenberg differential is explained by the isometries of $\L^3$ that are not inherited by $\Nil$ through the duality, the so-called \emph{Lorentz boosts}, which do not preserve the timelike unit Killing direction defining the duality.

In this paper we will exploit this approach in the Lie group $\Sol$, which is the most rigid of Thurston's eight model geometries~\cite{Scott}: its isometry group is $3$-dimensional and it admits no Killing vector field of constant length, so most techniques developed for the homogeneous spaces $\E(\kappa,\tau)$ with $4$-dimensional isometry group do not apply. Nonetheless, the theory of surfaces in $\Sol$ has experienced a remarkable development in recent years, as illustrated by the existence and uniqueness results for $H$-spheres~\cite{DM13}, the half-space theorems~\cite{DMR}, the solution of the Dirichlet and Jenkins--Serrin problems for the minimal surface equation~\cite{Nguyen}, or the solution to the Bonnet problem~\cite{Santiago}. However, a Bernstein problem in $\Sol$ has not been hitherto considered in the literature.

Our starting point is the observation that $\Sol$ is a Riemannian Killing submersion over the hyperbolic plane $\h^2$ in the sense of~\cite{LerMan,DLM}. More precisely, in the model $\h^2\times\R$ with metric $\frac{1}{u^2}(\df u^2+\df v^2)+u^2\df w^2$, where $\h^2=\{(u,v)\in\R^2:u>0\}$ is the half-plane model, the projection $(u,v,w)\mapsto(u,v)$ is a Riemannian submersion with zero bundle curvature whose fibers are the integral curves of the Killing vector field $\partial_w$, which has length $u$. The conformal duality developed by the first two authors and Lee~\cite{DLM} transforms minimal graphs in this model into spacelike maximal graphs in the product $\Mp=\mathbb{H}^2\times\mathbb{R}$ endowed with the Lorentzian warped-product metric $\gp=\frac{\df u^2+\df v^2-\df w^2}{u^2}$, known in Physics as the Poincaré model of the anti-de Sitter space, see~\cite{BB}. Actually, $\Mp$ is isometric to an open subset $\Omega$ of the anti-de Sitter space $\AdS$ (i.e., the universal cover of the quadric $\Hq\subset\mathbb{R}^4_2$ of constant sectional curvature $-1$). The domain $\Omega$ consists of the points that are not causally related to a fixed point $p_\infty$ in the ideal boundary of $\AdS$, and it will be called the \emph{invisible domain} of $p_\infty$. It is bounded by two degenerate surfaces, and its ideal boundary is a rhombus, see Figures~\ref{fig:invisible} and~\ref{fig:rhombus}. Therefore, entire minimal graphs in $\Sol$ can be produced as dual to entire maximal graphs in the incomplete space $\Omega$, and we will produce them from the entire maximal graphs of the complete space $\AdS$, which are well understood. Notice that the latter are in turn in one-to-one correspondence with entire spacelike graphs with constant mean curvature in $\L^3$ via a Lawson-type correspondence due to Palmer~\cite{Palmer} (or, alternatively, by combining the Calabi-type dualities of~\cite{Lee11,LeeMan} with Daniel's sister correspondence~\cite{Dan07}), so they are classified by the holomorphic quadratic differentials of Wan and Au--Wan. Furthermore, they are also related to the universal Teichmüller space by the work of Bonsante and Schlenker~\cite{BonSch10} (see also the survey~\cite{BonSep20}). Our main result reads as follows.

\begin{theorem}\label{thm:main}
Let $\Sigma_0$ be either $\C$ or $\D$, and let $Q$ be a holomorphic quadratic differential on $\Sigma_0$ such that $Q\not\equiv 0$ if $\Sigma_0=\C$. Let $\widetilde\Sigma_Q\subset\AdS$ be the entire maximal graph conformally equivalent to $\Sigma_0$ whose Hopf differential is $Q$, which is unique up to isometries, see Proposition~\ref{prop:SigmaQ}.
\begin{enumerate}[label=\emph{(\alph*)}]
 \item For each isometry $T$ of $\AdS$ such that $T(\widetilde\Sigma_Q)\cap\Omega\neq\emptyset$, the surface $T(\widetilde\Sigma_Q)\cap\Omega$ is an entire maximal graph in the Poincaré model $(\Mp,\gp)$, and its dual surface $\Sigma_{Q,T}$ is an entire minimal graph in $\Sol$.
 \item If $\Sigma_{Q,T}$ and $\Sigma_{Q',T'}$ are congruent by an isometry of $\Sol$ preserving the Killing submersion structure, then $\widetilde\Sigma_Q$ and $\widetilde\Sigma_{Q'}$ are congruent in $\AdS$, so $(\Sigma_0,Q)$ and $(\Sigma_0',Q')$ are equivalent.
 \item The surfaces $\Sigma_{Q,T}$ and $\Sigma_{Q,T'}$ are congruent by an isometry of $\Sol$ in the identity component if and only if $T'\in G\circ T\circ\mathrm{Stab}(\widetilde\Sigma_Q)$, where $G$ is a three-dimensional subgroup of isometries of $\AdS$ preserving $\Omega$. Therefore, each $Q$ generically gives rise to a generically $3$-parameter family of entire minimal graphs in $\Sol$, which are not congruent by isometries in the identity component (except if $\mathrm{Stab}(\widetilde\Sigma_Q)$ is not discrete).
\end{enumerate}
\end{theorem}

The condition $T(\widetilde\Sigma_Q)\cap\Omega\neq\emptyset$ is open and can be easily achieved after a suitable vertical translation in the standard cylinder model of $\AdS$, see Proposition~\ref{prop:position}. Item (a) follows from a careful analysis of the position of an entire maximal graph with respect to the degenerate boundary of $\Omega$ (Propositions~\ref{prop:position} and~\ref{prop:entire}); items (b) and (c) are consequences of the behaviour of the duality with respect to isometries (Proposition~\ref{prop:congruence}). The group $G$ in item (c) is generated by three Killing vector fields of $\Mp$ associated to the Killing vector fields of $\Sol$, whereas the three hidden parameters in the construction amount to a Lorentz boost of $\Mp$ (which preserves $\Omega$ but is not inherited by $\Sol$) and the position of the point $p_\infty$ with respect to the ideal boundary of $T(\widetilde\Sigma_Q)$.

Although the family of entire minimal graphs $\Sigma_{Q,T}$ given by Theorem~\ref{thm:main} is vast, we must point out that this is not a full classification. In Section~\ref{sec:non-entire-maximal}, we will show that there exist entire minimal graphs in $\Sol$ that cannot be of the form $\Sigma_{Q,T}$. Note that $Q$ is not, in general, induced as a holomorphic differential on $\Sigma_{Q,T}$ if there is a proper intersection with $\Omega$, but for any $Q$, we can choose $T$ such that $T(\widetilde\Sigma_Q)\subset\Omega$, in which case $Q$ is globally inherited by $\Sigma_{Q,T}$, see Remark~\ref{rmk:conformal-type}. This suggests that the quadratic differential is not the adequate classifying criterion, and the whole family might not be easily parametrizable.

Our duality also provides a harmonic map $\mathcal G^R:\Sigma\to\mathbb{H}^2$ for every minimal graph $\Sigma\subset\Sol$, not necessarily entire. This map $\mathcal G^R$ is in connection with the hyperbolic Gauss map of Fernández and Mira~\cite{FM07} (see also Daniel, Fernández and Mira~\cite{DFM}) by reaching $\frac{1}{2}$-surfaces in $\h^2\times\R$ as dual to maximal graphs in $\AdS$. Although this involves two rather incompatible dualities for maximal graphs in $\AdS$ (i.e., with two distinct vertical directions), the map $\mathcal G^R$ admits a simple analytic expression.

\begin{theorem}\label{thm:harmonic}
Let $\Sigma\subset\Sol$ be a minimal graph $w=f(u,v)$ over a simply connected domain $U\subset\h^2$, and let $w=\widetilde f(u,v)$ be its dual maximal graph in $\AdS$. Then the map $\mathcal{G}^R:U\to\h^2=\{z\in\C:\Imag(z)>0\}$ given by
\[\mathcal{G}^R=v-\widetilde f+\frac{u\,(i-u^2f_v)}{\sqrt{1+u^4(f_u^2+f_v^2)}+u^2f_u}\]
is harmonic with respect to the conformal structure of $\Sigma$. Moreover:
\begin{enumerate}[label=\emph{(\alph*)}]
 \item $\mathcal{G}^R$ is the right-invariant Gauss map of the dual maximal surface in $\AdS$, and it coincides with the Fernández--Mira~\cite{FM07} Gauss map of the dual surface in $\h^2(-4)\times\R$ with critical mean curvature $1$, up to an isometry of $\h^2$.
 \item The Hopf differential of $\mathcal G^R$ is $2i\Phi$, where $\Phi$ is the Hopf differential of the dual maximal surface in $\AdS$, and it coincides with the Daniel--Mira~\cite{DM13} holomorphic quadratic differential, up to a constant factor.
 \item This holomorphic Hopf differential $\Phi$ can be also expressed as
 \begin{equation}\label{eqn:Q-Sol}
 \Phi=\bigl(iP+2\langle X_z,E_2\rangle\langle X_z,E_3\rangle\bigr)\df z^2,
 \end{equation}
 where $X:\Sigma\to\Sol$ is a conformal parametrization of $\Sigma$ positively oriented with respect to $(u,v)$, $P\,\df z^2$ is its Hopf differential and $\{E_1,E_2,E_3\}$ is the left-invariant frame~\eqref{eqn:sol-frame} of $\Sol$. 
\end{enumerate}
\end{theorem}

The term $\widetilde f$ in the expression of $\mathcal{G}^R$ is not determined by the local geometry of $\Sigma$ so $\mathcal{G}^R$ cannot be seen as a Gauss map for a minimal surface in $\mathrm{Sol}_3$ in the spirit of~\cite{DFM}. Nevertheless, $\Phi$ is intrinsic and invariant under the orientation-preserving isometries of $\Sol$, and~\eqref{eqn:Q-Sol} is holomorphic on any minimal local graph in $\Sol$, see Section~\ref{sec:gauss}. In this sense, the duality reveals a hidden geometric meaning of the Daniel--Mira differential. In Proposition~\ref{prop:gauss}, we also present the harmonic map $\mathcal G^L$ coming from the left-invariant Gauss map in $\AdS$, and show that it does not give any further relevant information, since the $\mathcal G^L$ of $w=f(u,v)$ corresponds to the $\mathcal G^R$ of $w=-f(u,v)$, see Remark~\ref{rmk:GR-GL}. Note that these harmonic maps in $\Sol$ are different from that of Inoguchi and Lee~\cite{IL08}. Interestingly, the left and right invariant Gauss maps were used by Torralbo~\cite{Torralbo} to connect maximal surfaces in $\AdS$ with minimal surfaces in $\mathbb{H}^2\times\mathbb{R}$, a connection which is also unrelated to our duality. 

We also point out that $\Phi$, as written in~\eqref{eqn:Q-Sol}, is very similar in structure to the Abresch--Rosenberg differential~\cite{AR2} for $H$-surfaces in $\E(\kappa,\tau)$-spaces.

In Section~\ref{sec:examples}, we obtain some classification results and explicit examples. The key observation is that lightlike segments in the ideal boundary of the maximal dual produce infinite asymptotic boundary values of the minimal graph (Lemma~\ref{lem:infinite-values}), but the converse is not true, see Section~\ref{sec:Qis0}. Together with Tamburelli's description of complete maximal surfaces with polynomial Hopf differential in terms of lightlike polygons~\cite{Tam19}, this shows that, for any $v_1<\cdots<v_n$, there is an essentially unique parabolic entire minimal graph in $\Sol$ with non-zero polynomial quadratic differential $\Phi$ whose asymptotic boundary in the plane $u=0$ consists of the straight lines $v=v_j$, and $\Phi$ has degree $\lfloor\frac{n-1}{2}\rfloor$ (Theorem~\ref{thm:parabolic-boundary}). In particular, up to congruence, the only parabolic entire minimal graphs with constant $\Phi$ are the graph $w=v/u^2$ and the limit of Desmonts' minimal catenoids~\cite{Des15}, which we compute explicitly from Barbot surfaces, whereas those with $\Phi\equiv0$ are always hyperbolic and congruent to the graph $w=c/u$, with $c\geq0$, or $w=v/u$ (see Corollaries~\ref{coro:constant-differential} and~\ref{coro:vanishing-differential}). The graphs $w=c/u$, $w=v/u$ and $w=v/u^2$, as well as the planes $w=cv$, already appear (up to congruence) as examples of entire minimal graphs in~\cite[p.~7]{DM13}.

In contrast, the asymptotic boundary does not determine the entire minimal graph in the hyperbolic case: if $n$ is odd, we show that there is a non-parametric family of pairwise non-congruent hyperbolic examples with the same asymptotic lines (Corollary~\ref{coro:hyperbolic-boundary}). Barbot surfaces also provide explicit hyperbolic examples, new to the best of our knowledge. Finally, the aforementioned examples of entire minimal graphs that are not of the form $\Sigma_{Q,T}$ come from maximal surfaces invariant under one-parameter groups of isometries, including the planes $w=cv$ with $c\neq0$, and also from maximal surfaces with singularities outside $\Omega$, see Section~\ref{sec:non-entire-maximal}.

The paper is organized as follows. In Section~\ref{sec:preliminaries} we discuss several models of the anti-de Sitter space, the invisible domain $\Omega$ and its Poincaré model, whose Killing vector fields we compute explicitly, as well as the geometry of $\Sol$. Section~\ref{sec:duality} contains the duality and the proof of Theorem~\ref{thm:main}, and Section~\ref{sec:gauss} is devoted to the proof of Theorem~\ref{thm:harmonic}. Finally, Section~\ref{sec:examples} contains the classification results and examples described above.

\medskip
\noindent\textbf{Acknowledgements.} The authors are indebted to Francesco Bonsante, Benoît Daniel and Pablo Mira for their encouragement and for the insightful questions that shaped the final version of this work.

\medskip
\noindent\textbf{AI statement.} This research began in 2023, and substantial parts of it have been presented at international conferences since 2025. All original ideas and arguments belong exclusively to the authors, who take full responsibility for the content of the manuscript. LLMs were used solely to polish the final draft.

\section{Preliminaries}\label{sec:preliminaries}

We begin by recalling some basic facts about Killing submersions, which will be the common framework of all the ambient spaces in this paper. Let $M$ be a simply connected Riemannian surface and let $\tau,\mu\in\mathcal{C}^\infty(M)$ with $\mu>0$. Following~\cite{LerMan,DLM}, we denote by $\E(M,\tau,\mu)$ (resp.\ $\L(M,\tau,\mu)$) the unique simply connected Riemannian (resp.\ Lorentzian) $3$-manifold that admits a Riemannian submersion $\pi$ onto $M$ whose fibers are the integral curves of a Killing vector field $\xi$ such that $\langle\xi,\xi\rangle=\epsilon\mu^2$ with $\epsilon=1$ (resp.\ $\epsilon=-1$), and whose bundle curvature is $\tau$. 

If $M$ is a disk $U\subset\R^2$ with a conformal metric $\lambda^2(\df x^2+\df y^2)$, then these ambient spaces can be modelled as $U\times\R$ endowed with the metric
\begin{equation}\label{eqn:ambient-metric}
\lambda^2(\df x^2+\df y^2)+\epsilon\mu^2\left(\df z-\lambda a\,\df x-\lambda b\,\df y\right)^2,
\end{equation}
where $a,b\in\mathcal{C}^\infty(U)$ are any functions such that
\begin{equation}\label{eqn:tau}
\tau=\frac{\epsilon\mu}{2\lambda^2}\left((\lambda b)_x-(\lambda a)_y\right),
\end{equation}
see~\cite[\S2]{DLM}. In this model, the submersion reads $\pi(x,y,z)=(x,y)$, the vertical Killing vector field is $\xi=\partial_z$, and the vector fields
\begin{equation}\label{eqn:frame-Killing}
E_1=\tfrac{1}{\lambda}\partial_x+a\,\partial_z,\qquad E_2=\tfrac{1}{\lambda}\partial_y+b\,\partial_z,\qquad E_3=\tfrac{1}{\mu}\partial_z
\end{equation}
define a global orthonormal frame (where $E_3$ is timelike if $\epsilon=-1$). The warped products $M\times_\mu\R$ correspond to $\tau=0$, in which case we can choose $a=b=0$.

A \emph{graph} is a smooth section of $\pi$ defined on an open subset $U'\subset U$, i.e., a surface $z=h(x,y)$ with $h\in\mathcal{C}^\infty(U')$, and it is called \emph{entire} if $U'=U$. Let us consider
\begin{equation}\label{eqn:alpha-beta}
\alpha=\frac{h_x}{\lambda}-a,\qquad \beta=\frac{h_y}{\lambda}-b,\qquad\omega=\sqrt{1+\epsilon\mu^2(\alpha^2+\beta^2)}.
\end{equation}
In the Lorentzian case, the graph is spacelike if and only if $\alpha^2+\beta^2<\mu^{-2}$. The upward-pointing (future-pointing in the Lorentzian case) unit normal of a (spacelike) graph is $N=\frac{1}{\omega}(-\epsilon\mu\alpha E_1-\epsilon\mu\beta E_2+E_3)$, its angle function is $\nu=\langle N,\xi\rangle=\frac{\epsilon\mu}{\omega}$, and its mean curvature with respect to $N$ is given by
\begin{equation}\label{eqn:H}
2H=\frac{1}{\mu\lambda^2}\left[\frac{\partial}{\partial x}\left(\frac{\mu^2\lambda\,\alpha}{\omega}\right)+\frac{\partial}{\partial y}\left(\frac{\mu^2\lambda\,\beta}{\omega}\right)\right],
\end{equation}
see~\cite[\S2]{DLM} for a proof of these formulas. Note that~\eqref{eqn:H} is a divergence-type expression, which is the key to the duality that will be discussed in Section~\ref{sec:duality}.

\subsection{Some global models of the anti-de Sitter space}\label{sec:models}

The anti-de Sitter space $\Hq$ is the hypersurface of $\R^4_2=(\R^4,\df x_1^2+\df x_2^2-\df x_3^2-\df x_4^2)$ given by the equation $x_1^2+x_2^2-x_3^2-x_4^2=-1$ with the induced metric. It is a Lorentzian $3$-manifold of constant sectional curvature $-1$ homeomorphic to $\R^2\times\s^1$, and its universal cover, which will be denoted by $\AdS$, is the unique simply connected Lorentzian space form of constant curvature $-1$. We will also refer to $\AdS$ as the anti-de Sitter space when there is no possible confusion.

The quadric $\Hq$ can be identified with the Lie group $\SL$ by means of the linear map $\Phi_0:\R^4\to\mathcal{M}_2(\R)$ given by
\begin{equation}\label{eqn:F}
\Phi_0(x_1,x_2,x_3,x_4)=\begin{pmatrix}x_3+x_2&x_1-x_4\\x_1+x_4&x_3-x_2\end{pmatrix}.
\end{equation}
Since $\det \Phi_0(x)=-\langle x,x\rangle$ for all $x\in\R^4$, the restriction of $\Phi_0$ is an isometry from $\Hq$ onto $\SL$, when the latter is endowed with the bi-invariant metric $\langle X,X\rangle=-\det(X)$. In particular, left and right translations in $\SL$ are isometries of $\Hq$, and the identity element corresponds to the point $(0,0,1,0)$. The vector fields
\begin{align*}
V_1&=x_4\partial_{x_1}+x_3\partial_{x_2}+x_2\partial_{x_3}+x_1\partial_{x_4},\\
V_2&=x_3\partial_{x_1}-x_4\partial_{x_2}+x_1\partial_{x_3}-x_2\partial_{x_4},\\
V_3&=-x_2\partial_{x_1}+x_1\partial_{x_2}-x_4\partial_{x_3}+x_3\partial_{x_4}
\end{align*}
in $\Hq$ correspond to the left-invariant vector fields $p\mapsto p\,\xi_j$ in $\SL$, where
\begin{equation}\label{eqn:xi}
\xi_1=\begin{pmatrix}1&0\\0&-1\end{pmatrix},\qquad\xi_2=\begin{pmatrix}0&1\\1&0\end{pmatrix},\qquad\xi_3=\begin{pmatrix}0&-1\\1&0\end{pmatrix}.
\end{equation}
Since $-\det(\xi_1)=-\det(\xi_2)=1$ and $-\det(\xi_3)=-1$, we deduce that $\{V_1,V_2,V_3\}$ is a global orthonormal frame such that $V_3$ is timelike. Each $V_j$ is a Killing vector field because its flow consists of right translations, and $[V_1,V_2]=-2V_3$ (since $[\xi_1,\xi_2]=-2\xi_3$). Moreover, if we consider the model $\h^2(-4)=\{y\in\R^3_1:y_1^2+y_2^2-y_3^2=-\frac{1}{4},\ y_3>0\}$ of the hyperbolic plane with curvature $-4$ in the Lorentz--Minkowski space $\R^3_1=(\R^3,\df y_1^2+\df y_2^2-\df y_3^2)$, then the map $\pi:\Hq\to\h^2(-4)$ given by
\begin{equation}\label{eqn:pi}
\pi(x_1,x_2,x_3,x_4)=\left(x_1x_3+x_2x_4,\,x_1x_4-x_2x_3,\,\tfrac{1}{2}(x_1^2+x_2^2+x_3^2+x_4^2)\right)
\end{equation}
is a Riemannian submersion whose fibers are the integral curves of $V_3$, which are Euclidean circles in $\R^4_2$. Indeed, $V_3$ is vertical whereas $\{V_1,V_2\}$ is an orthonormal frame in the horizontal distribution, whence the bundle curvature $\tau=\frac{1}{2}\langle[V_1,V_2],V_3\rangle=1$ is constant (see~\cite[\S2]{DLM}), and $\pi$ lifts to a Lorentzian Killing submersion from $\AdS$ onto $\h^2(-4)$ with unit timelike Killing vector field and constant bundle curvature $1$. All in all, $\AdS$ is globally isometric to the Lorentzian Bianchi--Cartan--Vr\u{a}nceanu space $\L(\h^2(-4),1,1)$, also denoted by $\L(-4,1)$, see~\cite{Lee11,LeeMan}. The right-invariant vector fields in~\ref{eqn:xi} can be also described in terms of quaternions, see~\cite{LMP}. 

In coordinates, we will use three models for the anti-de Sitter geometry, the first two of them being global models for $\AdS$, whereas the third one will only cover an open subset of $\AdS$, see Section~\ref{sec:invisible}.

\medskip
\noindent\textbf{The cylinder model.} Consider the warped product $(\Mcyl,\gcyl)$, where
\begin{equation}\label{eqn:Mcw-gcw}
	\begin{aligned}
	\Mcyl&=\{(x,y,z)\in\R^3:r^2<1\},\\
	\gcyl&=\frac{4(\df x^2+\df y^2)}{(1-r^2)^2}-\frac{(1+r^2)^2}{(1-r^2)^2}\,\df z^2,
	\end{aligned}
\end{equation}
where $r^2=x^2+y^2$. Here, $(x,y,z)\mapsto(x,y)$ is a Lorentzian Killing submersion over the Poincaré disk model $\h^2=(\D,\tfrac{4}{(1-r^2)^{2}}(\df x^2+\df y^2))$, with Killing vector field $\partial_z$. The bundle curvature is zero, so that $\Mcyl=\L(\h^2,0,\frac{1+r^2}{1-r^2})$ with $\epsilon=-1$, $\lambda=\frac{2}{1-r^2}$, $\mu=\frac{1+r^2}{1-r^2}$ and $a=b=0$. The map $\Phi_1:\Mcyl\to\Hq$ given by
\[\Phi_1(x,y,z)=\left(\tfrac{2x}{1-r^2},\tfrac{2y}{1-r^2},\tfrac{1+r^2}{1-r^2}\cos(z),\tfrac{1+r^2}{1-r^2}\sin(z)\right)\]
is a locally isometric covering map, which induces a global isometry from $\Mcyl$ onto the universal cover $\AdS$. The vertical translations $(x,y,z)\mapsto(x,y,z+t)$ correspond to rotations in the $x_3x_4$-plane of $\R^4_2$. 

\medskip
\noindent\textbf{The BCV model.} The Bianchi--Cartan--Vr\u{a}nceanu model $(\Mbcv,\gbcv)$, given by
\begin{align*}
\Mbcv&=\{(x,y,z)\in\R^3:x^2+y^2<1\},\\
\gbcv&=\frac{\df x^2+\df y^2}{(1-r^2)^2}-\left(\df z-\frac{y\,\df x-x\,\df y}{1-r^2}\right)^2,
\end{align*}
where $r^2=x^2+y^2$, is the Killing submersion $\L(\h^2(-4),1,1)$ with $\epsilon=-1$, $\lambda=\frac{1}{1-r^2}$, $\mu=1$, $a=y$ and $b=-x$, see~\eqref{eqn:ambient-metric}. In particular, the vector fields
\begin{equation}\label{eqn:frame-bcv}
L_1=(1-r^2)\partial_x+y\,\partial_z,\qquad L_2=(1-r^2)\partial_y-x\,\partial_z,\qquad L_3=\partial_z,
\end{equation}
define a global orthonormal frame. The map $\Phi_2:\Mcyl\to\Mbcv$ with
\begin{align*}
\Phi_2(x,y,z)&=\left(\tfrac{2(x\cos(z)+y\sin(z))}{1+r^2},\tfrac{2(x\sin(z)-y\cos(z))}{1+r^2},z\right),\\
\Phi_2^{-1}(x,y,z)&=\left(\tfrac{x \cos (z)+y \sin (z)}{1+\sqrt{1-r^2}},\tfrac{x \sin (z)-y \cos(z)}{1+\sqrt{1-r^2}},z\right),
\end{align*}
is a global isometry, so $\Mbcv$ is also a global model of $\AdS$. Under the local isometry $\Phi_1\circ\Phi_2^{-1}:\Mbcv\to\Hq$, the Killing vector field $\partial_z$ corresponds to $V_3$, the origin of $\Mbcv$ corresponds to the identity matrix, and
\begin{equation}\label{eqn:pi-bcv}
\pi\circ\Phi_1\circ\Phi_2^{-1}(x,y,z)=\tfrac{1}{1-r^2}\left(x,y,\tfrac{1}{2}(1+r^2)\right).
\end{equation}
Note that the right-hand side agrees with the standard isometry between the disk $\D$ with the metric $\frac{1}{(1-r^2)^2}(\df x^2+\df y^2)$ and the hyperboloid $\h^2(-4)\subset\R^3_1$. 

\subsection{The invisible domain}\label{sec:invisible}

Consider the warped product $(\Mp,\gp)$ given by
\begin{align*}
\Mp&=\{(u,v,w)\in\R^3:u>0\},&\gp&=\frac{\df u^2+\df v^2-\df w^2}{u^2}.
\end{align*}
The projection $(u,v,w)\mapsto(u,v)$ defines a Lorentzian Killing submersion over the half-plane $\h^2=\{(u,v)\in\R^2:u>0\}$ (with the hyperbolic metric $\frac{1}{u^2}(\df u^2+\df v^2)$) with zero bundle curvature, whose fibers are the integral curves of the timelike Killing vector field $\partial_w$, which has length $\frac{1}{u}$. In other words, $\Mp$ is the Killing submersion $\L(\h^2,0,\tfrac{1}{u})$, which corresponds to the choice $\epsilon=-1$, $\lambda=\mu=\frac{1}{u}$ and $a=b=0$ in~\eqref{eqn:ambient-metric}. The map $\Phi_4:\Mp\to\Hq\subset\R^4_2$ given by
\begin{equation}\label{eqn:Phi4}
\Phi_4(u,v,w)=\left(\tfrac{v}{u},\tfrac{u^2+v^2-w^2-1}{2u},\tfrac{u^2+v^2-w^2+1}{2u},\tfrac{w}{u}\right)
\end{equation}
is an isometric embedding whose image is the open subset $\{x\in\Hq:x_3-x_2>0\}$. 
In the physics literature, $(u,v,w)$ are known as Poincaré coordinates, and $(\Mp,\gp)$ is called the Poincaré model of the anti-de Sitter space, see~\cite{BB,BonSch10}. 

Since $\Mp$ is simply connected, $\Phi_4$ lifts to an isometric embedding $\Phi_3:\Mp\to\Mcyl$ (i.e., such that $\Phi_1\circ\Phi_3=\Phi_4$), which reads:
\begin{equation}\label{eqn:phi3}
\Phi_3(u,v,w)=\left(\tfrac{2v}{2u+\sqrt{\varrho^2+4w^2}},\tfrac{-1+u^2+v^2-w^2}{2u+\sqrt{\varrho^2+4w^2}},2\arctan\Bigl(\tfrac{2 w}{\varrho +\sqrt{\varrho^2+4 w^2}}\Bigr)\right),
\end{equation}
where $\varrho=1+u^2+v^2-w^2$. The image $\Omega=\Phi_3(\Mp)$ consists of the points $(x,y,z)\in\Mcyl$ such that $-\pi<z<\pi$ and $(1+x^2+y^2)\cos(z)>2y$, and the inverse map $\Phi_3^{-1}:\Omega\to\Mp$ is given by
\[\Phi_3^{-1}(x,y,z)=\left(\tfrac{1-x^2-y^2}{(1+x^2+y^2)\cos(z)-2y},\tfrac{2x}{(1+x^2+y^2)\cos(z)-2y},\tfrac{(1+x^2+y^2)\sin (z)}{(1+x^2+y^2)\cos(z)-2y}\right).\]

The domain $\Omega\subset\Mcyl$ lies in between the following two entire graphs, which are symmetric with respect to the slice $z=0$:
\begin{equation}\label{eqn:lightlike-planes}
P_{\pm}=\left\{(x,y,z)\in \Mcyl:z=\pm\arccos\bigl(\tfrac{2y}{1+x^2+y^2}\bigr)\right\},
\end{equation}
and their induced metrics are degenerate. More precisely, $P_{\pm}$ admits the global parametrization
\begin{equation}\label{eqn:P-param}
\phi_{\pm}(t,s)=\left(\tfrac{s-1}{2\sqrt{s}+\sqrt{t^2+(s+1)^2}},\tfrac{t}{2\sqrt{s}+\sqrt{t^2+(s+1)^2}},\pm\arccos\bigl(\tfrac{t}{\sqrt{t^2+(s+1)^2}}\bigr)\right),
\end{equation}
with $t\in\R$ and $s>0$. The curve $t\mapsto\phi_{\pm}(t,s_0)$ is a lightlike geodesic orthogonal to the $s$-curves for all $s_0>0$, which makes $P_\pm$ degenerate. It projects to the arc of the circle of center $(\frac{2\sqrt{s_0}}{1-s_0},0)$ and radius $\frac{s_0+1}{|1-s_0|}$ (or to the vertical diameter of $\D$ if $s_0=1$), with endpoints $(0,1)$ and $(0,-1)$. Furthermore, we have that $\lim_{t\to+\infty}\phi_{\pm}(t,s)=p_\infty$ and $\lim_{t\to-\infty}\phi_{\pm}(t,s)=q^\pm_\infty$, where we have considered the ideal points $p_\infty=(0,1,0)$ and $q_\infty^\pm=(0,-1,\pm\pi)$, see Remark~\ref{rmk:compactification}. This means that $P_+$ is the future light cone of $p_\infty$ and the past light cone of $q^+_\infty$; similarly, $P_-$ is the past light cone of $p_\infty$ and the future light cone of $q^-_\infty$. Hence, $\Omega$ is the set of the points of $\AdS$ which are not causally related to $p_\infty$, and it is thus called the \emph{invisible domain} of $p_\infty$, cf.~\cite{BonSep20}.

\begin{figure}[ht] 
\centering
\includegraphics[height=5cm]{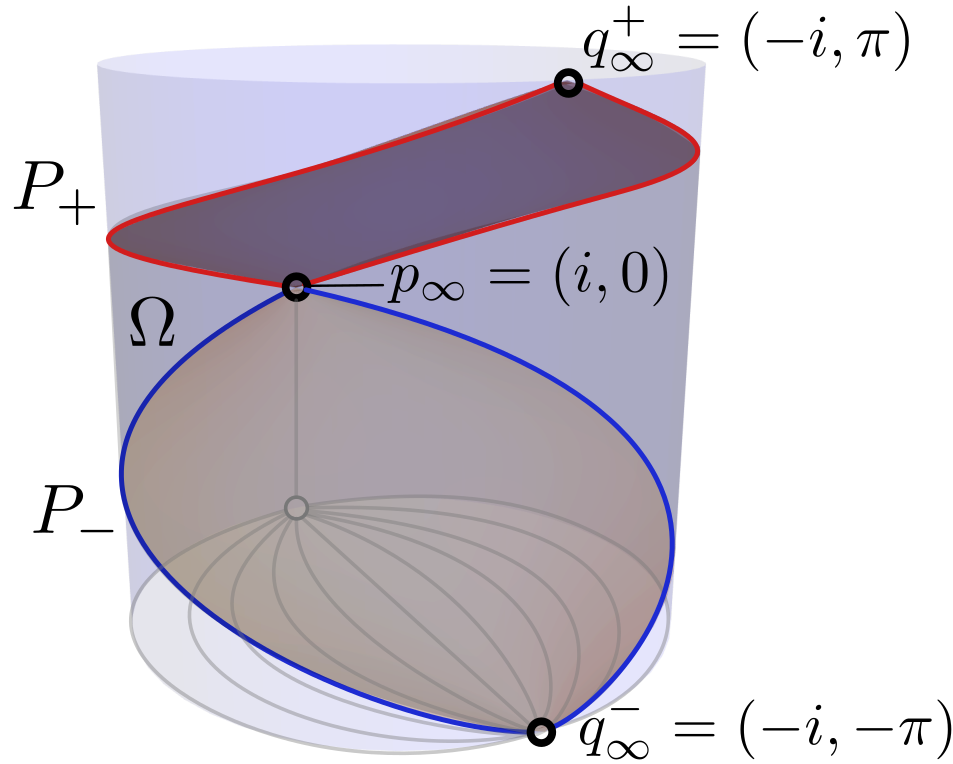}\hfill
\includegraphics[height=5cm]{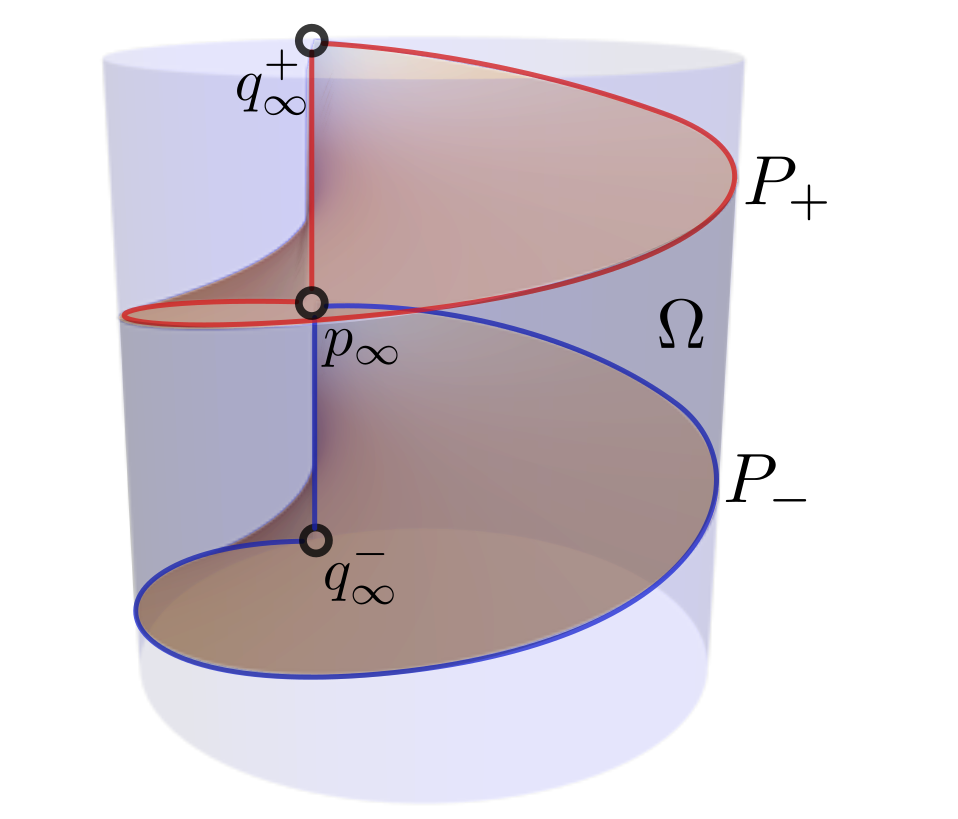}
\caption{The invisible domain $\Omega$ in the cylinder model $\Mcyl$ (left) and in the BCV model $\Mbcv$ (right). In both models, $\Omega$ is bounded by the degenerate surfaces $P_\pm$. In the projection from $\Mcyl$ to $\D$, we have drawn the spherical geodesics $s\mapsto\gamma_\psi(s)$ used in the proof of Proposition~\ref{prop:position}.}\label{fig:invisible}
\end{figure}

\begin{remark}\label{rmk:invisible-bcv}
We can also visualize the lightlike planes $P_\pm$ in the model $\Mbcv$ as
\[\Phi_2(P_\pm)=\left\{(x,y,z)\in \Mbcv:z=-\arctan\bigl(\tfrac{x}{1+y}\bigr)\pm\tfrac{\pi}{2}\right\}.\]
These surfaces are subsets of Euclidean helicoids whose axis is the vertical line $x=y+1=0$ (see Figure~\ref{fig:invisible}). Note that vertical geodesics of $\Mbcv$ leave $\Omega$ in finite time, so the Poincaré model $(\Mp,\gp)$ is not geodesically complete.
\end{remark}

\begin{remark}\label{rmk:compactification}
The ideal boundary of $\AdS$ can be described as in Bonsante and Seppi~\cite{BonSep20} by observing that $\gcyl=(\frac{1+r^2}{1-r^2})^2(g_{\s^2}-\df z^2)$, where $g_{\s^2}$ is the round metric on the open upper hemisphere $\s_+^2$ via the stereographic projection. Therefore, $\Mcyl$ is conformally equivalent to the product $\s^2_+\times\R$ endowed with the Lorentzian metric $g_{\s^2}-\df z^2$, which is half of Einstein's static universe. Consequently, there is a notion of ideal boundary of $\AdS$ and it can be identified with the asymptotic cylinder $\partial_\infty\AdS=\partial\D\times\R$ endowed with the flat Lorentzian metric $\df\theta^2-\df z^2$.

Hereafter, we use complex numbers to parametrize $\D$ as $(r,\theta)\mapsto re^{i\theta}$ when referring to the spherical distance and employ this compactification in our arguments. The function $\arccos(\frac{2y}{1+x^2+y^2})$ is nothing but the spherical distance $d_{\s^2}$ from the point $x+iy\in\overline\D$ to the ideal point $i\in\partial\D$ in the spherical metric $g_{\s^2}$. This confirms that $P_+$ and $P_-$ are the future and past light cones of $p_\infty=(i,0)\in\partial\D\times\R$, but it also reveals that a point $(x,y,z)\in\Mcyl$ belongs to $\Omega$ if and only if $|z|<d_{\s^2}(x+iy,i)$.

Indeed, the ideal boundary $\partial_\infty\Omega\subset\partial\D\times\R$ is the open rhombus (see Figure~\ref{fig:rhombus})
\begin{equation}\label{eqn:rhombus}
\partial_\infty\Omega=\{(e^{i\theta},t)\in\partial\D\times\R:|t|<d_{\s^2}(e^{i\theta},i)\},
\end{equation}
where $d_{\s^2}(e^{i\theta},i)\in[0,\pi]$ is just the angle between $e^{i\theta}$ and $i$ in this case. Actually, $\partial_\infty\Omega$ is a rotated square with vertices at $p_\infty=(i,0)$ (counted twice) and $q_\infty^\pm=(-i,\pm\pi)$. The two edges ending at $q^+_\infty$ (resp.\ $q^-_\infty$) are the lightlike ideal boundary of $P_+$ (resp.\ $P_-$). From the viewpoint of the Poincaré model, the ideal boundary $\{u=0\}$ of $\Mp$ is a copy of the Lorentz--Minkowski plane $\L^2$ with coordinates $(v,w)$, and the rhombus is its conformal compactification, with $p_\infty$ being the spacelike infinity and the lightlike edges being the lightlike infinity.
\end{remark}

\subsection{Killing vector fields of the Poincaré model}\label{sec:killing}

Consider the global orthonormal frame of $(\Mp,\gp)$ given by $\widetilde E_1=u\partial_u$, $\widetilde E_2=u\partial_v$ and $\widetilde E_3=u\partial_w$, where $\widetilde E_3$ is timelike. A straightforward computation using the Koszul formula shows that the Levi-Civita connection $\widetilde\nabla$ of $\gp$ satisfies
\begin{equation}\label{eqn:nabla-iw}
\begin{aligned}
\widetilde\nabla_{\widetilde E_1}\widetilde E_1&=0,&
\widetilde\nabla_{\widetilde E_2}\widetilde E_1&=-\widetilde E_2,&
\widetilde\nabla_{\widetilde E_3}\widetilde E_1&=-\widetilde E_3,\\
\widetilde\nabla_{\widetilde E_1}\widetilde E_2&=0,&
\widetilde\nabla_{\widetilde E_2}\widetilde E_2&=\widetilde E_1,&
\widetilde\nabla_{\widetilde E_3}\widetilde E_2&=0,\\
\widetilde\nabla_{\widetilde E_1}\widetilde E_3&=0,&
\widetilde\nabla_{\widetilde E_2}\widetilde E_3&=0,&
\widetilde\nabla_{\widetilde E_3}\widetilde E_3&=-\widetilde E_1.
\end{aligned}
\end{equation}
A vector field $X=f_1\widetilde E_1+f_2\widetilde E_2+f_3\widetilde E_3$ is Killing if and only if $\langle\widetilde\nabla_{\widetilde E_i}X,\widetilde E_j\rangle+\langle\widetilde\nabla_{\widetilde E_j}X,\widetilde E_i\rangle=0$ for all $i,j\in\{1,2,3\}$. Using~\eqref{eqn:nabla-iw}, these conditions yield the following six differential equations on the coefficient functions:
\begin{align*}
(f_1)_u&=0,&u(f_2)_u+u(f_1)_v+f_2&=0,&u(f_3)_u-u(f_1)_w+f_3&=0,\\
u(f_2)_v-f_1&=0,&u(f_3)_w-f_1&=0,&(f_3)_v-(f_2)_w&=0.
\end{align*}
This system can be integrated in terms of six parameters $a_1,a_2,a_3,a_4,a_5,a_6\in\R$:
\begin{align*}
f_1(u,v,w)&=2a_1v+2a_2w+a_3,\\
f_2(u,v,w)&=\tfrac{1}{u}\left(a_1(v^2+w^2-u^2)+2a_2vw+a_3v+a_4w+a_5\right),\\
f_3(u,v,w)&=\tfrac{1}{u}\left(2a_1vw+a_2(u^2+v^2+w^2)+a_3w+a_4v+a_6\right).
\end{align*}
These functions satisfy the system and produce a $6$-dimensional space of Killing vector fields, which is the maximal possible dimension. This gives the following six generators of the Lie algebra of Killing vector fields of $\Mp$:
\begin{equation}\label{eqn:killing}
\begin{aligned}
X_1&=\partial_v,&X_3&=u\,\partial_u+v\,\partial_v+w\,\partial_w,\\
X_2&=\partial_w,&X_4&=w\,\partial_v+v\,\partial_w,\\
X_5&=2uv\,\partial_u+(v^2+w^2-u^2)\,\partial_v+2vw\,\partial_w,\\
X_6&=2uw\,\partial_u+2vw\,\partial_v+(u^2+v^2+w^2)\,\partial_w.
\end{aligned}
\end{equation}
The flows of $X_1$ and $X_2$ are the translations $(u,v,w)\mapsto(u,v+t,w)$ and $(u,v,w)\mapsto(u,v,w+t)$, the flow of $X_3$ consists of the dilations $(u,v,w)\mapsto(e^tu,e^tv,e^tw)$, and the flow of $X_4$ consists of the Lorentz boosts
\begin{equation}\label{eqn:boosts-Mp}
(u,v,w)\mapsto\bigl(u,\,v\cosh(t)+w\sinh(t),\,v\sinh(t)+w\cosh(t)\bigr).
\end{equation} If we write $x=(u,v,w)$, the flows of $X_5$ and $X_6$ are given by
\[x\mapsto\frac{x-t\langle x,x\rangle_1(0,1,0)}{1-2tv+t^2\langle x,x\rangle_1},\qquad x\mapsto\frac{x+t\langle x,x\rangle_1(0,0,1)}{1-2tw-t^2\langle x,x\rangle_1},\]
respectively, where $\langle x,x\rangle_1=u^2+v^2-w^2$. These six groups of transformations preserve the plane $u=0$. However, the flows of $X_1,X_2,X_3,X_4$ are defined for all times on the whole $\Mp$, whereas those of $X_5$ and $X_6$ are not complete ($X_5$ and $X_6$ generate the so-called \emph{special conformal transformations} in the Lorentz--Minkowski metric $\df u^2+\df v^2-\df w^2$, which is conformal to the Poincaré model).

An isometry in the identity component of $\Iso(\AdS)$ that preserves $\Omega$ also preserves its future and past boundaries $P_\pm$, as well as the past endpoint $p_\infty$ of the lightlike generators of $P_+$. Since the isometry group of $\AdS$ acts transitively on its $2$-dimensional ideal boundary and the identity component of the stabilizer of $p_\infty$ has dimension $4$, it must coincide with the group generated by $X_1,X_2,X_3,X_4$. All in all, this proves the following result.

\begin{proposition}\label{prop:stabilizer}
The identity component of the subgroup of isometries of $\AdS$ preserving $\Omega$ is $4$-dimensional and generated by the flows of $X_1,X_2,X_3,X_4$. 
\end{proposition}

We are also interested in the Killing vector fields with constant length, since their integral curves are geodesics.

\begin{proposition}\label{prop:constant-length}
Given $s\in\R$, the Killing vector fields of $\Mp$ with constant squared norm equal to $s$ are
\[X_{A,B,C}^\pm=A(X_1\pm X_2)+B(X_3\pm X_4)+C(X_5\pm X_6),\]
where $A,B,C\in\R$ satisfy $B^2-4AC=s$. In the model $\SL$, they are given by
\[X_{A,B,C}^+(p)=p\begin{pmatrix}B&-2C\\2A&-B\end{pmatrix},\qquad X_{A,B,C}^-(p)=\begin{pmatrix}B&2A\\-2C&-B\end{pmatrix}p,\]
i.e., $X^+_{A,B,C}$ (resp.\ $X^-_{A,B,C}$) is left-invariant (resp.\ right-invariant).
\end{proposition}

\begin{proof}
Let $X=\sum_{i=1}^6c_iX_i$, where $c_1,\ldots,c_6\in\R$. The constancy of the square norm amounts to $u^2\langle X,X\rangle-s\,u^2=0$, which is a degree four equation by~\eqref{eqn:killing} whose coefficients must vanish. A long but straightforward computation shows that, after discarding repeated equations, this yields
\[c_3^2-2c_1c_5-2c_2c_6=s,\qquad c_i^2=c_{i+1}^2,\qquad c_ic_j=c_{i+1}c_{j+1},\qquad c_ic_{j+1}=c_{i+1}c_j,\]
for all $i,j\in\{1,3,5\}$. The equations $c_i^2=c_{i+1}^2$ allow us to write $c_{i+1}=\epsilon_ic_i$ with $\epsilon_i\in\{-1,1\}$ for $i\in\{1,3,5\}$, and then the equations $c_ic_j=c_{i+1}c_{j+1}$ give $\epsilon_i=\epsilon_j$ whenever $c_ic_j\neq0$, whence $(c_2,c_4,c_6)=\pm(c_1,c_3,c_5)$. Conversely, these relations imply all the above equations with $s=c_3^2-4c_1c_5$, and the first assertion follows by taking $(A,B,C)=(c_1,c_3,c_5)$. The second assertion follows after another long calculation by writing $X^\pm_{A,B,C}$ in $\SL$ by means of~\eqref{eqn:F} and~\eqref{eqn:Phi4}. 
\end{proof}

\begin{remark}\label{rmk:left-right-Killing}
	Observe that the isometry $(u,v,w)\mapsto(u,v,-w)$ of $\Mp$ leaves $X_1$, $X_3$ and $X_5$ invariant and interchanges $X_2$, $X_4$ and $X_6$ with their opposites, so it transforms $X_{A,B,C}^+$ into $X_{A,B,C}^-$. Moreover, the value of $X_{A,B,C}^\pm$ at the point $(u,v,w)=(1,0,0)$ is the vector $B\widetilde E_1+(A-C)\widetilde E_2\pm(A+C)\widetilde E_3$, confirming that there is a unique left-invariant (resp.\ right-invariant) Killing vector field taking a prescribed value at any given point. We deduce that the geodesics of $\Mp$ are, up to affine reparametrization, the integral curves of the vector fields $X^+_{A,B,C}$ (or $X^-_{A,B,C}$), and they are timelike, lightlike or spacelike depending on whether $B^2-4AC$ is negative, zero or positive. In particular, the unit timelike Killing vector fields correspond to $B^2-4AC=-1$, and each of them defines a Killing-submersion structure isometric to the BCV model.
\end{remark}

\begin{remark}\label{rmk:Killing-frame}
Consider the Killing vector fields
\begin{align*}
V_1^L&=X_3+X_4,&
V_2^L&=\tfrac{1}{2}(X_1+X_2-X_5-X_6),&
V_3^L&=\tfrac{1}{2}(X_1+X_2+X_5+X_6),\\
V_1^R&=X_3-X_4,&
V_2^R&=\tfrac{1}{2}(X_1-X_2-X_5+X_6),&
V_3^R&=\tfrac{1}{2}(X_2-X_1-X_5+X_6).
\end{align*}
The frames $\{V_1^L,V_2^L,V_3^L\}$ and $\{V_1^R,V_2^R,V_3^R\}$ are orthonormal, with $V_3^L$ and $V_3^R$ timelike and future-pointing. By Proposition~\ref{prop:constant-length}, these are the left-invariant and right-invariant fields $V_j^L(p)=p\,\xi_j$ and $V_j^R(p)=\xi_j\,p$ in $\SL$, respectively. Via the isometry $\Phi_2\circ\Phi_3:\Mp\to\Mbcv$, the frame~\eqref{eqn:frame-bcv} of $\Mbcv$ can be written as
\begin{equation}\label{eqn:relation-L-V}
L_1=\sin(2z)V_1^L+\cos(2z)V_2^L,\quad L_2=-\cos(2z)V_1^L+\sin(2z)V_2^L,\quad L_3=V_3^L,
\end{equation}
where $z$ is the third coordinate of $\Mbcv$.
\end{remark}

\subsection{The geometry of \texorpdfstring{$\mathrm{Sol}_3$}{Sol3}}\label{sec:sol}

The Lie group $\Sol$ is the semidirect product $\R^2\rtimes_A\R$, with $A=(\begin{smallmatrix}-1&0\\0&1\end{smallmatrix}\!)$, that is, $\R^3$ with the product
\[(x_1,x_2,x_3)\ast(y_1,y_2,y_3)=(x_1+e^{-x_3}y_1,\ x_2+e^{x_3}y_2,\ x_3+y_3).\]
Its standard left-invariant metric $e^{2x_3}\df x_1^2+e^{-2x_3}\df x_2^2+\df x_3^2$ has isometry group of dimension three. Its identity component consists of left translations, and the isotropy group of the origin is isomorphic to the dihedral group of order eight, generated by $(x_1,x_2,x_3)\mapsto(-x_1,x_2,x_3)$, $(x_1,x_2,x_3)\mapsto(x_1,-x_2,x_3)$ and $(x_1,x_2,x_3)\mapsto(x_2,x_1,-x_3)$, see~\cite{MP12}. This is also the model used by Daniel and Mira~\cite{DM13} in their study of constant mean curvature spheres.

Here we will use a different model, namely the half-space $\{(u,v,w)\in\R^3:u>0\}$ endowed with the Riemannian metric
\begin{equation}\label{eqn:sol-metric}
\frac{\df u^2+\df v^2}{u^2}+u^2\,\df w^2.
\end{equation}
This model shows up when considering the (orientation-reversing) change of variables $(u,v,w)=(e^{-x_3},x_1,x_2)$, which maps the left translations of $\Sol$ into
\begin{equation}\label{eqn:sol-isometries}
(u,v,w)\mapsto(\lambda u,\lambda v+a,\lambda^{-1}w+b),\qquad \lambda>0,\ a,b\in\R.
\end{equation}
So, the Killing vector fields of $\Sol$ are spanned by $\partial_v$, $\partial_w$ and $u\partial_u+v\partial_v-w\partial_w$, whereas the aforesaid three generators of the isotropy group at $(1,0,0)$ become
\begin{equation}\label{eqn:isotropy-sol}
I_1(u,v,w)=(u,-v,w),\quad I_2(u,v,w)=(u,v,-w),\quad I_3(u,v,w)=(\tfrac{1}{u},w,v).
\end{equation} 
The metric~\eqref{eqn:sol-metric} exhibits the Killing submersion structure $\Sol=\E(\h^2,0,u)$ with Killing vector field $\partial_w$, i.e., that one with $\epsilon=1$, $\lambda=\frac{1}{u}$, $\mu=u$ and $a=b=0$ in~\eqref{eqn:ambient-metric}. Note that the algebraic isometries~\eqref{eqn:sol-isometries} and $I_1$ and $I_2$ preserve the Killing vector field $\partial_w$ up to a constant factor, whereas $I_3$ does not since it maps $\partial_w$ to $\partial_v$.

The natural orthonormal frame in this Killing submersion is
\begin{equation}\label{eqn:sol-frame}
E_1=u\,\partial_u=-\partial_{x_3},\qquad E_2=u\,\partial_v=e^{-x_3}\partial_{x_1},\qquad E_3=\tfrac{1}{u}\,\partial_w=e^{x_3}\partial_{x_2},
\end{equation}
and will be considered positively oriented. This frame is left-invariant, since so are $\partial_{x_3}$, $e^{-x_3}\partial_{x_1}$ and $e^{x_3}\partial_{x_2}$ in the standard model, and it satisfies $[E_1,E_2]=E_2$, $[E_1,E_3]=-E_3$ and $[E_2,E_3]=0$. Moreover, the Koszul formula easily gives the Levi-Civita connection $\overline\nabla$ of $\Sol$:
\begin{equation}\label{eqn:nabla-sol}
\begin{aligned}
\overline\nabla_{E_1}E_1&=0,&
\overline\nabla_{E_2}E_1&=-E_2,&
\overline\nabla_{E_3}E_1&=E_3,\\
\overline\nabla_{E_1}E_2&=0,&
\overline\nabla_{E_2}E_2&=E_1,&
\overline\nabla_{E_3}E_2&=0,\\
\overline\nabla_{E_1}E_3&=0,&
\overline\nabla_{E_2}E_3&=0,&
\overline\nabla_{E_3}E_3&=-E_1.
\end{aligned}
\end{equation}
%

\section{Duality and existence of entire minimal graphs}\label{sec:duality}

From now on, the anti-de Sitter space $\AdS$ will be oriented so that the Poincaré coordinates $(u,v,w)$ are positively oriented, and time-oriented so that $\partial_w$ is future-pointing in $\Omega$ (equivalently, the Killing vector fields $\partial_z$ of the cylinder and BCV models are future-pointing). Given a spacelike surface $\widetilde\Sigma$ in $\AdS$ with future-pointing unit normal $\widetilde N$, we will say that a conformal parameter $z=x+iy$ on $\widetilde\Sigma$ is \emph{positively oriented} if $\{\partial_x,\partial_y,\widetilde N\}$ is positively oriented, and we define the \emph{Hopf differential} of $\widetilde\Sigma$ as $\Phi=\langle\widetilde\nabla_{\partial_z}\partial_z,\widetilde N\rangle\,\df z^2$, where $\widetilde\nabla$ is the Levi-Civita connection of $\AdS$. If $\widetilde\Sigma$ is maximal, then Codazzi equation implies that $\Phi$ is a holomorphic quadratic differential. Similar conventions will be used in $\L^3$ and $\Sol$.

\subsection{Asymptotic behaviour of spacelike graphs}\label{sec:maximal}

The behaviour at infinity of spacelike graphs is well known, see~\cite[Lemma~3.1]{BonSch10} and~\cite[Lemma~4.1.3]{BonSep20}, but we will provide the proof in the cylinder model for completeness. Note that this agrees with the compactification of the ideal boundary, since spacelike graphs are just graphs in $\s^2_+\times\R$ of functions $\widetilde f$  such that $|\nabla^{\s^2}\widetilde f|<1$, see Remark~\ref{rmk:compactification}.

\begin{lemma}\label{lemma:spacelike-cw}
A graph $z=\widetilde f(x,y)$ in $\Mcyl$ is spacelike if and only if
\[\widetilde f_x^2+\widetilde f_y^2<\frac{4}{(1+x^2+y^2)^2},\]
in which case, if the graph is entire, $\widetilde f$ extends continuously to $\overline\D$, and its ideal boundary $\partial_\infty\widetilde\Sigma\subset\partial_\infty\AdS=\partial\D\times\R$ is the graph of the restriction $\widetilde f|_{\partial\D}$, which is a $1$-Lipschitz function with respect to the angular parameter in $\partial\D$.
\end{lemma}

\begin{proof}
A graph $z=\widetilde f(x,y)$ in $\Mcyl$ has $\alpha=\frac{\widetilde f_x}{\lambda}$ and $\beta=\frac{\widetilde f_y}{\lambda}$ by~\eqref{eqn:alpha-beta}, and the spacelike condition $\alpha^2+\beta^2<\mu^{-2}$ amounts to the inequality in the statement. Note that this implies that $\widetilde f$ is $\frac{2}{1+r_0^2}$-Lipschitz on the annulus $r_0\leq r<1$, so it can be extended as a $\frac{2}{1+r_0^2}$-Lipschitz function to $r_0\leq r\leq 1$ for all $0<r_0<1$. As $r_0\to 1$, we find that the extension is $1$-Lipschitz on $\partial\D$.
\end{proof}

\begin{figure}[ht]
\centering
\begin{tikzpicture}[scale=0.85]
\begin{scope}
\fill[blue!6] (0,0) -- (2,2) -- (4,0) -- (2,-2) -- cycle;
\draw[->] (-0.3,0) -- (4.5,0) node[right] {\small $\theta$};
\draw[->] (0,-2.4) -- (0,2.5) node[above] {\small $t$};
\draw[thick,red] (0,0) -- (2,2) -- (4,0);
\draw[thick,blue] (0,0) -- (2,-2) -- (4,0);
\draw[very thick,domain=0:4,samples=100] plot (\x,{0.509*sin(90*\x)+0.382});
\fill (0,0) circle (1.5pt) node[below left] {\small $p_\infty$};
\fill (4,0) circle (1.5pt) node[below right] {\small $p_\infty$};
\fill (2,2) circle (1.5pt) node[above] {\small $q^+_\infty$};
\fill (2,-2) circle (1.5pt) node[below] {\small $q^-_\infty$};
\node[red] at (0.65,1.45) {\small $\partial_\infty P_+$};
\node[blue] at (0.65,-1.45) {\small $\partial_\infty P_-$};
\node[black] at (2.3,0.8) {\small $\partial_\infty \widetilde\Sigma$};
\end{scope}
\begin{scope}[xshift=6.5cm,yshift=-2cm]
\fill[blue!6] (0,0) rectangle (4,4);
\draw[->] (-0.3,0) -- (4.5,0) node[right] {\small $a$};
\draw[->] (0,-0.3) -- (0,4.5) node[above] {\small $b$};
\draw[thick,blue] (0,0) -- (4,0) -- (4,4);
\draw[thick,red] (0,0) -- (0,4) -- (4,4);
\begin{scope}
\clip (0,0) rectangle (4,4);
\draw[very thick,domain=0:4,samples=200] plot ({\x-0.509*sin(90*\x)-0.382},{\x+0.509*sin(90*\x)+0.382});
\end{scope}
\fill (0,0) circle (1.5pt) node[below left] {\small $p_\infty$};
\fill (4,4) circle (1.5pt) node[above right] {\small $p_\infty$};
\fill (4,0) circle (1.5pt) node[below right] {\small $q^-_\infty$};
\fill (0,4) circle (1.5pt) node[above left] {\small $q^+_\infty$};
\node[black] at (1.8,2.8) {\small $\partial_\infty \widetilde\Sigma$};
\end{scope}
\end{tikzpicture}
\caption{Left: the rhombus $\partial_\infty\Omega\subset\partial\D\times\R$ (whose left and right vertices are identified), in which $\partial_\infty\widetilde\Sigma$ is the graph of a $1$-Lipschitz function. Right: in lightlike coordinates, the rhombus becomes a square, in which $\partial_\infty\widetilde\Sigma$ is a non-decreasing curve. In this example, $\partial_\infty\widetilde\Sigma$ passes above $p_\infty$, so $\widetilde\Sigma$ intersects $P_+$ but not $P_-$.}\label{fig:rhombus}
\end{figure}
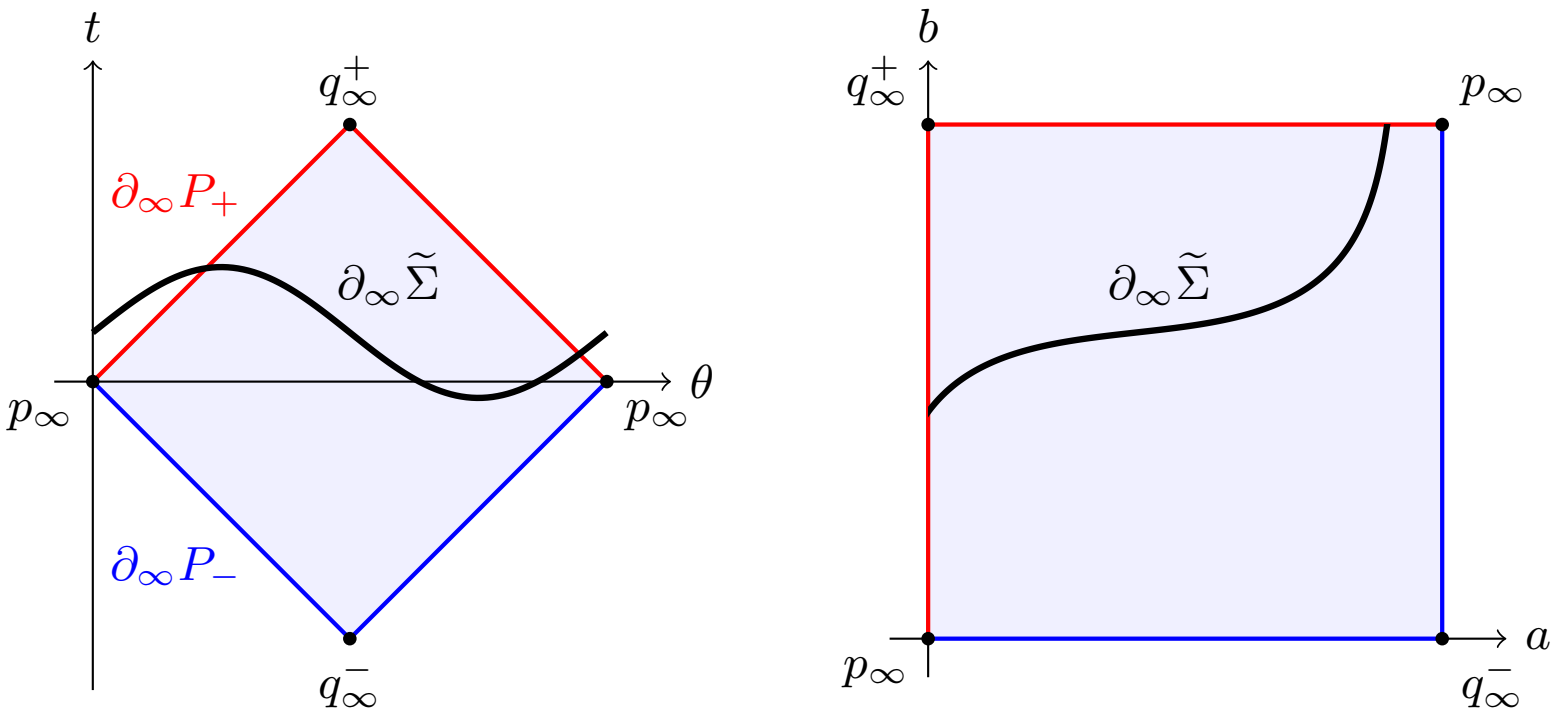

Now we will see how the ideal boundary $\partial_\infty\widetilde\Sigma$ of an entire spacelike graph meets the ideal boundary of $\Omega$. Following~\eqref{eqn:rhombus}, we parametrize $\partial\D\times\R$ by $(\theta,t)\mapsto(ie^{i\theta},t)$, where $\theta\in[0,2\pi]$, so that $p_\infty=(i,0)$ corresponds to $(0,0)$ and $(2\pi,0)$, and $\partial_\infty\Omega$ is the rhombus $\{(\theta,t):|t|<\min\{\theta,2\pi-\theta\}\}$. In the lightlike coordinates $a=\theta-t$ and $b=\theta+t$, this rhombus becomes the square $(0,2\pi)\times(0,2\pi)$ after a rotation of angle $\frac{\pi}{4}$ (see Figure~\ref{fig:rhombus}), and the vertices $p_\infty$, $q^+_\infty$ and $q^-_\infty$ become $(0,0)\equiv(2\pi,2\pi)$, $(0,2\pi)$ and $(2\pi,0)$, respectively. If we write $\widetilde f|_{\partial\D}$ as a function $\varphi(\theta)=\widetilde f(ie^{i\theta})$, then $\partial_\infty\widetilde\Sigma$ becomes the curve $\theta\mapsto(\theta-\varphi(\theta),\theta+\varphi(\theta))$, whose components are non-decreasing functions of $\theta$ because $\varphi$ is $1$-Lipschitz. In other words, the intersection $\partial_\infty\widetilde\Sigma\cap\partial_\infty\Omega$ is a monotone curve in the square, which is an idea that goes back to Bonsante and Seppi (cf.~\cite{BonSep20}). 

Next result shows that the position of $\widetilde\Sigma$ with respect to $\Omega$ is determined by its relative position to the points $p_\infty$ and $q_\infty^\pm$.

\begin{proposition}\label{prop:position}
Let $\widetilde\Sigma\subset\Mcyl$ be an entire spacelike graph $z=\widetilde f(x,y)$, where $\widetilde f$ is extended continuously to $\overline\D$ as in Lemma~\ref{lemma:spacelike-cw}.
\begin{enumerate}[label=\emph{(\alph*)}]
 \item $\widetilde\Sigma\cap\Omega\neq\emptyset$ if and only if $|\widetilde f(-i)|<\pi$, i.e., if and only if $\partial_\infty\widetilde\Sigma$ passes strictly between the vertices $q^-_\infty$ and $q^+_\infty$ of the rhombus $\partial_\infty\Omega$.
 \item $\widetilde\Sigma\subset\Omega$ if and only if $\widetilde f(i)=0$, i.e., if and only if $p_\infty\in\partial_\infty\widetilde\Sigma$.
 \item If $|\widetilde f(-i)|<\pi$ and $\widetilde f(i)>0$ (resp.\ $\widetilde f(i)<0$), then $\widetilde\Sigma\cap P_-=\emptyset$ (resp.\ $\widetilde\Sigma\cap P_+=\emptyset$), and $\widetilde\Sigma\cap P_+$ (resp.\ $\widetilde\Sigma\cap P_-$) is a properly embedded curve that divides $\widetilde\Sigma$ into two simply-connected components, namely $\widetilde\Sigma\cap\Omega$ and $\widetilde\Sigma-\overline\Omega$.
\end{enumerate}
In particular, $\widetilde\Sigma\cap\Omega$ is either empty or simply connected, and $\widetilde\Sigma$ intersects at most one of the lightlike planes $P_+$ and $P_-$ (in which case the intersection is transversal).
\end{proposition}

\begin{proof}
Let $\Pi:\overline\D\times\mathbb{R}\to \overline\D$ be the natural projection, where we identify $\overline{\D}$ with the round closed upper hemisphere $\overline{\s}^2_+$. In view of Remark~\ref{rmk:compactification}, $\Pi(\widetilde\Sigma\cap\Omega)$ consists of the points $re^{i\theta}\in\D$ such that $|\widetilde f(re^{i\theta})|<d_{\s^2}(re^{i\theta},i)$.  Moreover, $\mathbb{D}$ is foliated by the unit-speed curves $\gamma_\psi(s)=\frac{\sin(s)\cos(\psi)+i\cos(s)}{1+\sin(s)\sin(\psi)}$, with $\psi\in(0,\pi)$, which are half great circles of $\s^2_+$ joining $\gamma_\psi(0)=i$ and $\gamma_\psi(\pi)=-i$ (see Figure~\ref{fig:invisible}), whence $d_{\s^2}(\gamma_\psi(s),i)=s$ for all $s\in(0,\pi)$. 

Consider the functions $h_\pm(\psi,s)=s\mp \widetilde f(\gamma_\psi(s))$, so that $\gamma_\psi(s)\in\Pi(\widetilde\Sigma\cap\Omega)$ if and only if $h_+(\psi,s)>0$ and $h_-(\psi,s)>0$. By the comment before Lemma~\ref{lemma:spacelike-cw}, we have $\frac{\partial h_\pm}{\partial s}=1\mp\langle\nabla^{\s^2}\widetilde f,\gamma_\psi'\rangle>0$, so $h_\pm(\psi,\cdot)$ is strictly increasing and it extends continuously to $[0,\pi]$ with $h_\pm(\psi,0)=\mp \widetilde f(i)$ and $h_\pm(\psi,\pi)=\pi\mp \widetilde f(-i)$.

On the one hand, if $\widetilde f(i)=0$, then $h_\pm(\psi,0)=0$, so $h_\pm>0$ on $(0,\pi)\times(0,\pi)$ and $\widetilde\Sigma\subset\Omega$. Conversely, if $\widetilde\Sigma\subset\Omega$, then the inequality $|\widetilde f(re^{i\theta})|<d_{\s^2}(re^{i\theta},i)$ gives $\widetilde f(i)=0$ as we take the limit $re^{i\theta}\to i$, so item (b) is proved.

On the other hand, if $|\widetilde f(-i)|\geq\pi$, then either $h_+(\psi,\pi)\leq 0$ or $h_-(\psi,\pi)\leq 0$, so one of the functions $h_\pm$ is negative on the whole $(0,\pi)\times(0,\pi)$ by monotonicity, whence $\widetilde\Sigma\cap\Omega=\emptyset$. Assume now that $|\widetilde f(-i)|<\pi$ and $\widetilde f(i)>0$. Then $h_->0$ everywhere, so $\widetilde\Sigma\cap P_-=\emptyset$, whereas $h_+(\psi,0)<0<h_+(\psi,\pi)$, so for each $\psi\in(0,\pi)$ there is a unique $s(\psi)\in(0,\pi)$ such that $h_+(\psi,s(\psi))=0$. By the implicit function theorem, $\psi\mapsto s(\psi)$ is smooth, so the projection of $\widetilde\Sigma\cap P_+$ is the properly embedded curve $\{\gamma_\psi(s(\psi)):\psi\in(0,\pi)\}$, and the projection of $\widetilde\Sigma\cap\Omega$ is the set $\{\gamma_\psi(s):\psi\in(0,\pi),\ s(\psi)<s<\pi\}$, which is homeomorphic to a disk. The case $\widetilde f(i)<0$ is analogous, and items (a) and (c) are proved.
\end{proof}

\begin{remark}\label{rmk:conformal-type}
Since $\Iso(\AdS)$ acts transitively on its ideal boundary, given an entire spacelike graph $\widetilde\Sigma\subset\AdS$ we can always find isometries $T$ such that $T(\widetilde\Sigma)\cap\Omega\neq\emptyset$ or even $T(\widetilde\Sigma)\subset\Omega$, e.g., the vertical translation $(x,y,z)\mapsto(x,y,z-\widetilde f(i))$. Assume now that $\widetilde\Sigma$ is maximal and conformally equivalent to $\Sigma_0\in\{\C,\D\}$. Then $T(\widetilde\Sigma)\cap\Omega$ is conformally equivalent to $\Sigma_0$ if $p_\infty\in T(\partial_\infty\widetilde\Sigma)$, and conformally equivalent to $\D$ otherwise, since it is a proper simply connected domain of $T(\widetilde\Sigma)$.
\end{remark}

\subsection{Dual graphs}\label{sec:dual} 

Let $M$ be a simply connected Riemannian surface and let $\tau,H,\mu\in\mathcal C^\infty(M)$ with $\mu>0$. Given $U\subset M$ simply connected, there is a bijective correspondence (up to vertical translations) between graphs over $U$ with mean curvature $H$ in $\E(M,\tau,\mu)$ and spacelike graphs over $U$ with mean curvature $\tau$ in $\L(M,H,\frac{1}{\mu})$. If $M$ is parametrized as in~\eqref{eqn:ambient-metric}, then these corresponding graphs are characterized by the so-called \emph{twin relations}
\begin{equation}\label{eqn:twin-general}
(\widetilde\alpha,\widetilde\beta)=\left(\frac{-\mu^2\beta}{\omega},\frac{\mu^2\alpha}{\omega}\right),\qquad\omega\,\widetilde\omega=1,
\end{equation}
where the functions $\alpha,\beta,\omega$ and $\widetilde\alpha,\widetilde\beta,\widetilde\omega$ are computed as in~\eqref{eqn:alpha-beta} in $\E(M,\tau,\mu)$ and $\L(M,H,\tfrac{1}{\mu})$, respectively. Moreover, the angle functions satisfy $\widetilde\nu=-\nu^{-1}$, and the diffeomorphism between corresponding graphs that commutes with the projections is conformal, the induced metrics being related by $\widetilde{\mathrm{I}}=\mu^{-2}\nu^2\,\mathrm{I}$. These graphs are called \emph{dual}, see~\cite{DLM} for a complete reference on duality.

In the particular case of $\Sol=\E(\h^2,0,u)$ and the Poincaré model $\Mp=\L(\h^2,0,\frac{1}{u})$, both over the half-plane model, given a simply-connected open subset $U\subset\h^2$, two functions $f,\widetilde f\in\mathcal{C}^\infty(U)$ span the graphs $w=f(u,v)$ in $\Sol$ and $w=\widetilde f(u,v)$ in $\Mp$. By~\eqref{eqn:alpha-beta} and~\eqref{eqn:H}, we have $(\alpha,\beta)=(uf_u,uf_v)$ and $(\widetilde\alpha,\widetilde\beta)=(u\widetilde f_u,u\widetilde f_v)$, and also
\begin{equation}\label{eqn:W}
\omega=\sqrt{1+u^4(f_u^2+f_v^2)},\qquad \widetilde \omega=\sqrt{1-\widetilde f_u^2-\widetilde f_v^2}.
\end{equation}
The upward-pointing (future-pointing) unit normals are 
\begin{equation}\label{eqn:N}
N=-\tfrac{u^2f_u}{\omega}E_1-\tfrac{u^2f_v}{\omega}E_2+\tfrac{1}{\omega}E_3,\qquad\widetilde N=\tfrac{\widetilde f_u}{\widetilde \omega}\widetilde E_1+\tfrac{\widetilde f_v}{\widetilde \omega}\widetilde E_2+\tfrac{1}{\widetilde\omega}\widetilde E_3,
\end{equation}
and their mean curvatures are given by
\begin{equation}\label{eqn:H-sol}
2H=u\left[\tfrac{\partial}{\partial u}\left(\tfrac{u^2f_u}{\omega}\right)+\tfrac{\partial}{\partial v}\left(\tfrac{u^2f_v}{\omega}\right)\right],\qquad 
2\widetilde H=u^3\left[\tfrac{\partial}{\partial u}\left(\tfrac{\widetilde f_u}{u^2\widetilde \omega}\right)+\tfrac{\partial}{\partial v}\left(\tfrac{\widetilde f_v}{u^2\widetilde \omega}\right)\right].
\end{equation}
If $H=\widetilde H=0$, then the graphs are dual if and only if
\begin{equation}\label{eqn:twin}
\begin{aligned}
	\widetilde f_u&=\frac{-u^2f_v}{\sqrt{1+u^4(f_u^2+f_v^2)}},&\widetilde f_v&=\frac{u^2f_u}{\sqrt{1+u^4(f_u^2+f_v^2)}},\\
f_u&=\frac{\widetilde f_v}{u^2\sqrt{1-\widetilde f_u^2-\widetilde f_v^2}},& f_v&=\frac{-\widetilde f_u}{u^2\sqrt{1-\widetilde f_u^2-\widetilde f_v^2}}.
\end{aligned}
\end{equation}
Note that $f$ and $\widetilde f$ determine each other up to additive constants. The integrability conditions of~\eqref{eqn:twin} are nothing but the minimal surface equation for $f$ and the maximal surface equation for $\widetilde f$. If we express $N=N_1E_1+N_2E_2+N_3E_3$, then the twin relations can be also written as
\begin{equation}\label{eqn:twin-N}
\widetilde f_u=N_2,\qquad \widetilde f_v=-N_1,\qquad \widetilde\omega=N_3,
\end{equation}
an expression that will be particularly useful in Section~\ref{sec:gauss}.

Now, we will analyze the behaviour of the duality with respect to isometries. The result is stated in general form, which can be of interest for future reference.

\begin{proposition}\label{prop:isometries}
Let $M$ be a non-compact simply connected Riemannian surface, let $\tau,H,\mu\in\mathcal{C}^\infty(M)$ with $\mu>0$, and let $h:M\to M$ be an isometry. Set $\sigma_h=1$ if $h$ preserves the orientation and $\sigma_h=-1$ otherwise, and assume that
\[\mu\circ h=c\,\mu,\qquad\tau\circ h=\sigma_h\,\tau,\qquad H\circ h=H\]
for some constant $c>0$. Let $\xi$ and $\widetilde\xi$ be the vertical Killing vector fields of $\E(M,\tau,\mu)$ and $\L(M,H,\mu^{-1})$, respectively, and let $\pi,\widetilde\pi$ denote the Killing submersions.
\begin{enumerate}[label=\emph{(\alph*)}]
 \item There are isometries $F$ of $\E(M,\tau,\mu)$ and $\widetilde F$ of $\L(M,H,\mu^{-1})$, unique up to vertical translations, such that $\pi\circ F=h\circ\pi$, $\widetilde\pi\circ\widetilde F=h\circ\widetilde\pi$, and
 \[F_*\xi=c^{-1}\xi,\qquad \widetilde F_*\widetilde\xi=\sigma_h c\,\widetilde\xi.\]
 
 \item If $\Sigma\subset\E(M,\tau,\mu)$ and $\widetilde\Sigma\subset\L(M,H,\mu^{-1})$ are dual graphs over a simply connected domain $U\subset M$, then $F(\Sigma)$ and $\widetilde F(\widetilde\Sigma)$ are dual graphs over $h(U)$.
\end{enumerate}
\end{proposition}

\begin{proof}
Item (a) is a standard lifting argument as in~\cite[Thm.~2.8]{Man14}. In the case we will apply this result in this work ($\tau=H\equiv0$), it can be checked by a direct calculation, writing $\E(M,0,\mu)$ (resp.\ $\L(M,0,\mu^{-1})$) as $M\times\R$ with the warped-product metric $\df s_M^2+\mu^2\df z^2$ (resp.\ $\df s_M^2-\mu^{-2}\df z^2$). In this setting, $F(p,z)=(h(p),c^{-1}z)$ (resp.\ $\widetilde F(p,z)=(h(p),\sigma_hc\,z)$) up to a vertical translation.

As for item (b), let $f,\widetilde f\in\mathcal{C}^\infty(U)$ be the functions defining $\Sigma$ and $\widetilde\Sigma$ as graphs over some prescribed initial sections. The geometry of $\Sigma$ (resp.\ $\widetilde\Sigma$) is governed by the generalized gradient $Gf=\nabla_M f-Z$ (resp.\ $\widetilde G\widetilde f=\nabla_M\widetilde f-\widetilde Z$) in the sense of~\cite{DLM}. Here, $Z=\pi_*(\overline\nabla d)$ (resp.\ $\widetilde Z=\widetilde\pi_*(\widetilde\nabla\widetilde d)$) and $d$ (resp.\ $\widetilde d$) stands for the signed Killing distance along vertical fibers of $\E(M,\tau,\mu)$ (resp.\ $\L(M,H,\frac{1}{\mu})$) from the initial section, which is computed by parametrizing each fiber with constant speed $\mu$ (resp.\ $\frac{1}{\mu}$). If $F_0$ (resp.\ $\widetilde F_0$) denotes the initial section over $U$ and we take $F\circ F_0\circ h^{-1}$ (resp.\ $\widetilde F\circ\widetilde F_0\circ h^{-1}$) as initial section over $h(U)$, then $Z$ (resp.\ $\widetilde Z$) becomes $c^{-1}h_*Z$ (resp.\ $\sigma_hc\,h_*\widetilde Z$), since $F_*\xi=c^{-1}\xi$ (resp.\ $\widetilde F_*\widetilde\xi=\sigma_hc\,\widetilde\xi$).

Now, the twin relations~\eqref{eqn:twin-general} can be written as
\[\frac{\mu^2\,Gf}{\sqrt{1+\mu^2|Gf|^2}}=-J\,\widetilde G\widetilde f,\]
where $J$ is the $\frac\pi2$-rotation in $TM$, see~\cite[Eq.~(3.2)]{DLM}. The graphs $F(\Sigma)$ and $\widetilde F(\widetilde\Sigma)$ are defined over these initial sections by the functions $f_h=c^{-1}f\circ h^{-1}$ and $\widetilde f_h=\sigma_hc\,\widetilde f\circ h^{-1}$, and the above discussion shows that, given $p\in U$ and $q=h(p)$, the generalized gradients are transformed as $Gf_h(q)=c^{-1}\df h_p(Gf(p))$ and $\widetilde G\widetilde f_h(q)=\sigma_hc\,\df h_p(\widetilde G\widetilde f(p))$. Since $\mu(q)=c\mu(p)$, we get $\mu(q)^2|Gf_h(q)|^2=\mu(p)^2|Gf(p)|^2$, and hence
\begin{align*}
\frac{\mu(q)^2\,Gf_h(q)}{\sqrt{1+\mu(q)^2|Gf_h(q)|^2}}&=c\,\df h_p\left(\frac{\mu(p)^2\,Gf(p)}{\sqrt{1+\mu(p)^2|Gf(p)|^2}}\right)\\
&=-c\,\df h_p\bigl(J\,\widetilde G\widetilde f(p)\bigr)=-\sigma_hc\,J\,\df h_p\bigl(\widetilde G\widetilde f(p)\bigr)=-J\,\widetilde G\widetilde f_h(q),
\end{align*}
where we have used that $\df h\circ J=\sigma_h\,J\circ\df h$. Therefore, $f_h$ and $\widetilde f_h$ also satisfy the twin relations and we are done.
\end{proof}

In the case of $\Sol=\E(\h^2,0,u)$ and $\Mp=\L(\h^2,0,u^{-1})$, the isometries $h$ of the half-plane such that $u\circ h=c\,u$ are precisely those fixing the ideal point $\infty$, i.e., the isometries $h(u,v)=(\lambda u,\lambda v+a)$ and $h(u,v)=(\lambda u,-\lambda v+a)$ with $\lambda>0$ and $a\in\R$. Proposition~\ref{prop:isometries} and the invariance of~\eqref{eqn:twin} under $(f,\widetilde f)\mapsto(-f,-\widetilde f)$ yield the following correspondences:
\begin{enumerate}[label=(\roman*)]
 \item the translations $(u,v,w)\mapsto(u,v+a,w)$ in $\Sol$ correspond to the same translations $(u,v,w)\mapsto(u,v+a,w)$ in $\Mp$;
 \item the isometry $(u,v,w)\mapsto(\lambda u,\lambda v,\lambda^{-1}w)$ of $\Sol$ corresponds to the dilation $(u,v,w)\mapsto(\lambda u,\lambda v,\lambda w)$ of $\Mp$;
 \item the isometries $(u,v,w)\mapsto(u,-v,w)$ and $(u,v,w)\mapsto(u,v,-w)$ of $\Sol$ correspond to $(u,v,w)\mapsto(u,-v,-w)$ and $(u,v,w)\mapsto(u,v,-w)$ in $\Mp$, resp.
\end{enumerate}
In particular, we get a correspondence between Killing vector fields:
\begin{equation}\label{eqn:killing-correspondence}
\begin{array}{ccc}
\text{Killing fields of }\Sol&&\text{Killing fields of }\Mp\\[2pt]
\partial_v&\longleftrightarrow&X_1=\partial_v,\\
\partial_w&\longleftrightarrow&X_2=\partial_w,\\
u\partial_u+v\partial_v-w\partial_w&\longleftrightarrow&X_3=u\partial_u+v\partial_v+w\partial_w.
\end{array}
\end{equation}
Hence, in view of~\eqref{eqn:sol-isometries} and Proposition~\ref{prop:stabilizer}, the duality reveals an isomorphism between the identity component of the isometry group of $\Sol$ and the subgroup $G$ of $\Iso(\AdS)$ generated by the flows of $X_1,X_2,X_3$. We shall say that these isometries are \emph{compatible} with the duality (up to vertical translations).

\begin{remark}\label{rmk:hidden}
The subgroup of isometries of $\AdS$ in the identity component that preserve $\Omega$ has dimension four by Proposition~\ref{prop:stabilizer}, and the Lorentz boosts spanned by $X_4=w\partial_v+v\partial_w$ are the only ones (up to composition with elements of $G$) that are not inherited by $\Sol$ through the duality. Hence, every isometry $T$ in an open subset of $\Iso(\AdS)$ can be written as $T=S\circ B\circ C$, where $S$ comes from an isometry of $\mathrm{Sol}_3$, $B$ is a Lorentz boost and $C$ belongs to the abelian group spanned by $X_5$ and $X_6$. The factors $B$ and $C$ account for the three \emph{hidden} parameters in our construction, where $C$ is uniquely determined by the point $T^{-1}(p_\infty)$.
\end{remark}

\subsection{The construction of entire graphs in \texorpdfstring{$\mathrm{Sol}_3$}{Sol3}}
This section is devoted to completing the proof of Theorem~\ref{thm:main}.

\begin{proposition}\label{prop:entire}
Let $\widetilde\Sigma\subset\AdS$ be an entire spacelike graph such that $\widetilde\Sigma\cap\Omega\neq\emptyset$. Then $\widetilde\Sigma\cap\Omega$ is an entire spacelike graph in the Poincaré model $\Mp$. If, in addition, $\widetilde\Sigma$ is maximal, then the dual graph of $\widetilde\Sigma\cap\Omega$ is an entire minimal graph in $\Sol$.
\end{proposition}

\begin{proof}
We will identify $\Omega$ with $\Mp$ via $\Phi_3$. Since $\partial_w$ is timelike in $\Mp$, its integral curves are timelike curves of $\AdS$, so each of them intersects $\widetilde\Sigma$ at most once (indeed, if $\widetilde\Sigma$ is the graph $z=f_0(x,y)$ in $\Mcyl$, then $z-f_0(x,y)$ is strictly increasing along future-pointing timelike curves by Lemma~\ref{lemma:spacelike-cw}). Also, $\widetilde\Sigma$ is transversal to these (timelike) integral curves, whence $\widetilde\Sigma\cap\Omega$ is a spacelike graph $w=\widetilde f(u,v)$ over an open subset $V\subset\h^2$, and $\widetilde f_u^2+\widetilde f_v^2<1$ by the spacelike condition after~\eqref{eqn:alpha-beta}.

Let us show that $V=\h^2$ by contradiction. Assume that there is a point $q\in\h^2\smallsetminus V$, and fix any $p\in V$. We can consider the maximal $t_0\in(0,1]$ such that $p+t(q-p)\in V$ for all $0\leq t<t_0$. Since $\widetilde f$ is $1$-Lipschitz along the segment, the limit $w_0=\lim_{t\to t_0}\widetilde f(p+t(q-p))$ exists, so the points of $\widetilde\Sigma\cap\Omega$ over the segment converge to $(q_0,w_0)$ as $t\to t_0$, where $q_0=p+t_0(q-p)\in\h^2$. Since $(q_0,w_0)$ is an interior point of $\Mp\equiv\Omega$ and $\widetilde\Sigma$ is closed in $\AdS$, we infer that $(q_0,w_0)\in\widetilde\Sigma\cap\Omega$, i.e., $q_0\in V$, so $q_0\neq q$. As $V$ is open, the segment can be extended beyond $q_0$ inside $V$, which contradicts the maximality of $t_0$. 

Finally, if $\widetilde\Sigma$ is maximal, the duality yields the entire minimal graph in $\Sol$.
\end{proof}

\begin{proposition}\label{prop:congruence}
Let $\widetilde\Sigma_1,\widetilde\Sigma_2\subset\AdS$ be entire maximal graphs such that $\widetilde\Sigma_1\cap\Omega\neq\emptyset$ and $\widetilde\Sigma_2\cap\Omega\neq\emptyset$, and let $\Sigma_1,\Sigma_2\subset\Sol$ be the dual entire minimal graphs. If there is $F\in\Iso(\Sol)$ preserving the Killing direction such that $F(\Sigma_1)=\Sigma_2$, then there is $S\in\Iso(\AdS)$ that preserves $\Omega$ and the Killing direction of $\Mp$ such that $S(\widetilde\Sigma_1)=\widetilde\Sigma_2$. If $F$ lies in the identity component of $\Iso(\Sol)$, then $S\in G$ (the group in the statement of Theorem~\ref{thm:main} generated by the flows of the Killing vector fields $X_1,X_2,X_3$).
\end{proposition}

\begin{proof}
By Proposition~\ref{prop:isometries} and the subsequent discussion, there is an isometry $S$ of $\Mp$ preserving its Killing submersion structure (spanned by $X_1,X_2,X_3$ if $F$ lies in the identity component) such that the dual of $F(\Sigma_1)$ is $S(\widetilde\Sigma_1\cap\Omega)$ up to a vertical translation. Since the dual of $\Sigma_2=F(\Sigma_1)$ is $\widetilde\Sigma_2\cap\Omega$, which is also determined up to vertical translations, after composing $S$ with a vertical translation of $\Mp$ we can assume that $S(\widetilde\Sigma_1\cap\Omega)=\widetilde\Sigma_2\cap\Omega$. Now $S$ extends to an isometry of $\AdS$ that preserves $\Omega$, so the entire maximal graphs $S(\widetilde\Sigma_1)$ and $\widetilde\Sigma_2$ coincide on the open subset $\widetilde\Sigma_2\cap\Omega$, so they coincide everywhere by analyticity.
\end{proof}

The cornerstone of the classification of entire graphs with critical constant mean curvature in $\mathbb{E}(\kappa,\tau)$ (see~\cite{FM07,FM09,DFM,Man19}) is the work of Wan~\cite{Wan} (hyperbolic case) and Au and Wan~\cite{AW} (parabolic case). Now we adapt it to $\AdS$.

\begin{proposition}\label{prop:SigmaQ}
Let $\Sigma_0$ be $\C$ or $\D$, and let $Q$ be a holomorphic quadratic differential on $\Sigma_0$ such that $Q\not\equiv 0$ if $\Sigma_0=\C$. Then there exists an entire maximal graph $\widetilde\Sigma_Q\subset\AdS$ conformally equivalent to $\Sigma_0$ whose Hopf differential is $Q$ (with respect to a positively oriented conformal parametrization by $\Sigma_0$). It is unique up to isometries of $\AdS$, and every entire maximal graph in $\AdS$ arises in this way.
\end{proposition}

\begin{proof}
Let $\Sigma\subset\L^3$ be the entire spacelike $1$-graph with Hopf differential equal to $Q$ (defined up to isometries of $\mathbb{L}^3$ preserving time-orientation) given by~\cite{Wan,AW}. The Calabi--Lee duality transforms $\Sigma$ into an entire minimal graph in the Heisenberg group $\mathrm{Nil}_3(1)=\E(0,1)$. Then, Daniel's sister correspondence~\cite{Dan07} produces an isometric $1$-multigraph $\widetilde\Sigma^*$ in $\mathbb{H}^2(-4)\times\mathbb{R}=\E(-4,0)$, which is an entire graph by the work of Hauswirth, Rosenberg and Spruck~\cite{HRS}, and finally the Calabi--Lee duality transforms $\widetilde\Sigma^*$ into an entire maximal graph $\widetilde\Sigma$ in $\AdS=\L(-4,1)$. The statement follows from the fact that all these steps are reversible and conformal, preserving the holomorphic object (the Hopf differential in $\mathbb{L}^3$ or $\AdS$, and the Abresch--Rosenberg differential in $\mathrm{Nil}_3$ or $\mathbb{H}^2\times\mathbb{R}$), possibly up to a constant factor depending on the specific normalizations, see~\cite{DFM,Man19}.
\end{proof}

Given $(\Sigma_0,Q)$, we will denote by $\widetilde\Sigma_Q$ the entire maximal graph with Hopf differential $Q$ given by Proposition~\ref{prop:SigmaQ}. We will say that two pairs $(\Sigma_0,Q)$ and $(\Sigma_0',Q')$ as above are \emph{equivalent} if the corresponding entire maximal graphs $\widetilde\Sigma_Q$ and $\widetilde\Sigma_{Q'}$ are congruent in $\AdS$, i.e., $Q'$ is obtained from $Q$ by means of a conformal automorphism of $\Sigma_0$, possibly composed with a complex conjugation $z\mapsto\bar z$ (if the isometry reverses the orientation of $\AdS$ but preserves the time orientation, or vice versa), possibly with a change of sign if the isometry reverses the time orientation. 

If $T$ is an isometry of $\AdS$ such that $T(\widetilde\Sigma_Q)\cap\Omega\neq\emptyset$, since $\widetilde\Sigma_Q$ is complete, so is $T(\widetilde\Sigma_Q)$, and hence $T(\widetilde\Sigma_Q)$ is also an entire maximal graph by~\cite[Thm.~4.12]{LeeMan}. We will denote by $\Sigma_{Q,T}\subset\Sol$ the dual of $T(\widetilde\Sigma_Q)\cap\Omega$, which is well defined up to vertical translations.

\begin{proof}[Proof of Theorem~\ref{thm:main}]
Item (a) is a consequence of the previous discussion. Item (b) follows from Proposition~\ref{prop:congruence} applied to $\widetilde\Sigma_1=T(\widetilde\Sigma_Q)$ and $\widetilde\Sigma_2=T'(\widetilde\Sigma_{Q'})$, which yields an isometry of $\AdS$ mapping $\widetilde\Sigma_Q$ to $\widetilde\Sigma_{Q'}$. As for item (c), if $T'=S\circ T\circ R$ with $S\in G$ and $R\in\mathrm{Stab}(\widetilde\Sigma_Q)$, then $T'(\widetilde\Sigma_Q)\cap\Omega=S(T(\widetilde\Sigma_Q)\cap\Omega)$ because $S$ preserves $\Omega$, so $\Sigma_{Q,T'}$ is the image of $\Sigma_{Q,T}$ by the isometry of $\Sol$ corresponding to $S$ under~\eqref{eqn:killing-correspondence}, up to a vertical translation. Conversely, if $\Sigma_{Q,T'}$ is the image of $\Sigma_{Q,T}$ by an isometry in the identity component of the isometry group of $\Sol$, then Proposition~\ref{prop:congruence} gives some $S\in G$ such that $S(T(\widetilde\Sigma_Q))=T'(\widetilde\Sigma_Q)$, i.e., $T^{-1}\circ S^{-1}\circ T'\in\mathrm{Stab}(\widetilde\Sigma_Q)$, and hence $T'\in G\circ T\circ\mathrm{Stab}(\widetilde\Sigma_Q)$.

Finally, the set $\mathcal{T}_Q$ of isometries $T$ in the identity component such that $T(\widetilde\Sigma_Q)\cap\Omega\neq\emptyset$ is open (by Proposition~\ref{prop:position}) and non-empty (by Remark~\ref{rmk:conformal-type}) in the $6$-dimensional identity component of the isometry group of $\AdS$, and the group $G$ acts freely on it by composition on the left. Therefore, if $\mathrm{Stab}(\widetilde\Sigma_Q)$ is discrete, the quotient $G\backslash\mathcal{T}_Q/\mathrm{Stab}(\widetilde\Sigma_Q)$, which parametrizes the graphs $\Sigma_{Q,T}$ up to isometries in the identity component of $\Sol$, has dimension $6-3=3$.
\end{proof}

\begin{remark}
The three parameters in Theorem~\ref{thm:main} correspond to the hidden isometries described in Remark~\ref{rmk:hidden}. Two of them account for the choice of the point $T^{-1}(p_\infty)$ in the ideal boundary of $\AdS$, which determines the region $\widetilde\Sigma_Q\cap T^{-1}(\Omega)$ that is transformed into an entire minimal graph of $\Sol$. The third one is the Lorentz boost generated by $X_4$, which preserves $\Omega$ but changes the vertical direction of the Poincaré model with respect to which the duality is performed. This is analogous to the $2$-parameter family of entire minimal graphs in $\Nil$ associated with a given differential, which corresponds to the Lorentz boosts of $\L^3$, see~\cite{Man19}. Notice that the dimension count in Theorem~\ref{thm:main} may fail if $\widetilde\Sigma_Q$ is invariant under a continuous subgroup of $\Iso(\AdS)$.
\end{remark}

\section{A harmonic Gauss map for minimal graphs in \texorpdfstring{$\mathrm{Sol}_3$}{Sol3}}\label{sec:gauss}

Let $\widetilde\Sigma\subset\AdS$ be a spacelike maximal surface with future-pointing unit normal $\widetilde N$. Since the vertical Killing vector field of the BCV model $\Mbcv=\L(-4,1)$ is timelike, $\widetilde\Sigma$ is locally a graph in $\Mbcv$, so the duality transforms it locally into a $1$-graph $\Sigma^*$ in $\E(-4,0)=\h^2(-4)\times\R$. We will consider the BCV frame~\eqref{eqn:frame-bcv} and the frame $\{E_1^*=(1-r^2)\partial_x,E_2^*=(1-r^2)\partial_y,E_3^*=\partial_z\}$ in $\E(-4,0)$, where $\h^2(-4)$ is the disk $\D$ with the metric $\frac{1}{(1-r^2)^2}(\df x^2+\df y^2)$. If we write $\widetilde N=\widetilde N_1L_1+\widetilde N_2L_2+\widetilde N_3L_3$ and $N^*=N_1^*E_1^*+N_2^*E_2^*+N_3^*E_3^*$ for the upward-pointing unit normal of $\Sigma^*$ at the point over the same point of the base, then the expressions of the unit normals given in Section~\ref{sec:preliminaries} and the twin relations~\eqref{eqn:twin-general} yield
\begin{equation}\label{eqn:twin-normals}
N_1^*+iN_2^*=\frac{i(\widetilde N_1+i\widetilde N_2)}{\widetilde N_3},\qquad N_3^*=\frac{1}{\widetilde N_3}.
\end{equation}
Fernández and Mira~\cite{FM07} showed that $\frac{1}{2}\sqrt{-\kappa}$-surfaces in $\h^2(\kappa)\times\R$ have a harmonic hyperbolic Gauss map. In the model we are using, it is given by
\begin{equation}\label{eqn:G-bcv}
\mathcal{G}^*=\frac{N_1^*+iN_2^*+\zeta(1+N_3^*)}{\bar\zeta(N_1^*+iN_2^*)+1+N_3^*}=\frac{i(\widetilde N_1+i\widetilde N_2)+\zeta(1+\widetilde N_3)}{i\bar\zeta(\widetilde N_1+i\widetilde N_2)+1+\widetilde N_3},
\end{equation}
see~\cite{DFM}, where $\zeta=x+iy$ and we have used~\eqref{eqn:twin-normals}. Note that $\mathcal{G}^*$ takes values in the unit disk $\D$ and it is harmonic for the hyperbolic metric $\frac{4|\df\zeta|^2}{(1-|\zeta|^2)^2}$ with respect to the conformal structure of $\Sigma^*$ or $\widetilde\Sigma$. The terms in~\eqref{eqn:G-bcv} only depend on the point of $\widetilde\Sigma$ and its unit normal, so it defines a map $\mathcal{G}^*:\widetilde\Sigma\to\D$ for any spacelike surface $\widetilde\Sigma\subset\AdS$, and $\mathcal{G}^*$ is harmonic if $\widetilde\Sigma$ is maximal.

We will now employ the Lie group model $\SL$ of the anti-de Sitter geometry by considering $\mathcal{G}^L,\mathcal{G}^R:\widetilde\Sigma\to\mathfrak{sl}_2(\R)$ the left-invariant and right-invariant Gauss maps, given by $\mathcal G^L(p)=p^{-1}\widetilde N(p)$ and $\mathcal G^R(p)=\widetilde N(p)p^{-1}$, introduced by Aiyama, Akutagawa and Wan~\cite{AAW}.

On the one hand, an element $(\begin{smallmatrix}a&b\\c&-a\end{smallmatrix})\in\mathfrak{sl}_2(\mathbb{R})$ is unit timelike and future-pointing if $a^2+bc=-1$ and $c>0$, in which case it is identified with $\frac{a+i}{c}\in\h^2=\{z\in\C:\Imag(z)>0\}$. This identification is an isometry from the upper sheet of the hyperboloid of unit timelike vectors of $\mathfrak{sl}_2(\mathbb{R})$ to $\mathbb{H}^2$. This is connected to the BCV model by the differential of $\Phi_1\circ\Phi_2^{-1}:\Mbcv\to\mathbb{H}^3_1$ at the origin, which maps $L_1$, $L_2$ and $L_3$ to $(1,0,0,0)$, $(0,-1,0,0)$ and $(0,0,0,1)$, respectively. By means of~\eqref{eqn:F}, a unit future-pointing vector $Z=Z_1L_1+Z_2L_2+Z_3L_3$ at the origin is identified with $(\begin{smallmatrix}-Z_2&Z_1-Z_3\\Z_1+Z_3&Z_2\end{smallmatrix})\in\mathfrak{sl}_2(\mathbb{R})$, and thus with $\frac{i-Z_2}{Z_1+Z_3}\in\mathbb{H}^2$.

Hence, at the origin we can identify $\mathcal G^R=\frac{i-\widetilde N_2}{\widetilde N_1+\widetilde N_3}\in\mathbb{H}^2$, and by the Möbius isometric transformation $\mathcal{M}:\h^2\to\D$ defined by $\mathcal{M}(q)=\frac{1-i\bar q}{\bar q-i}$, we find that $\mathcal{M}\circ\mathcal G^R=\frac{i\widetilde N_1-\widetilde N_2}{1+\widetilde N_3}$ there. Since the left translations $p\mapsto ap$ preserve $L_3$ and induce isometries of the base, and both $\mathcal G^R$ and $\mathcal{G}^*$ are equivariant with respect to them (see Proposition~\ref{prop:isometries} and~\cite[Thm.~3.1]{DFM}), we find that
\begin{equation}\label{eqn:G-right}
 \mathcal{M}\circ\mathcal G^R=\mathcal G^*=\frac{i(\widetilde N_1+i\widetilde N_2)+\zeta(1+\widetilde N_3)}{i\bar\zeta(\widetilde N_1+i\widetilde N_2)+1+\widetilde N_3}.
\end{equation}

On the other hand, we will use the left-invariant frame $\{V_1^L,V_2^L,V_3^L\}$ in Remark~\ref{rmk:Killing-frame} and identify $(\begin{smallmatrix}a&b\\c&-a\end{smallmatrix})$ with $\frac{a-i}{b}=-\frac{c}{a+i}\in\h^2$, i.e., we compose the previous identification with the isometry $q\mapsto-\frac{1}{q}$ of $\h^2$, which amounts to applying it to minus the transpose matrix (recall that the transposition $p\mapsto p^\top$ interchanges left and right translations). By expressing $p^{-1}\widetilde N=b_1\xi_1+b_2\xi_2+b_3\xi_3$, a straightforward change of basis using~\eqref{eqn:relation-L-V} shows that
 \begin{equation}\label{eqn:G-left}
\mathcal M\circ\mathcal G^L=-\frac{b_1+ib_2}{1+b_3}=-ie^{-2i z}\frac{\widetilde N_1+i\widetilde N_2}{1+\widetilde N_3},
\end{equation}
where $z$ is the third coordinate of $\Mbcv$.

\begin{proposition}\label{prop:gauss}
Let $\Sigma\subset\Sol$ be a minimal graph $w=f(u,v)$ over a simply connected domain $U\subset\h^2$, and let $\widetilde\Sigma$ be its dual maximal graph $w=\widetilde f(u,v)$ in $\Mp$. Then the right-invariant and left-invariant Gauss maps of $\widetilde\Sigma$ are given by
\begin{equation}\label{eqn:G}
\mathcal G^R=v-\widetilde f+u\,\frac{N_2+i\,N_3}{1-N_1},\qquad \mathcal G^L=v+\widetilde f-u\,\frac{1-N_1}{N_2+iN_3},
\end{equation}
where $N=N_1E_1+N_2E_2+N_3E_3$ is the upward-pointing unit normal of $\Sigma$. Moreover, $\mathcal{G}^R$ and $\mathcal{G}^L$ are harmonic with respect to the conformal structure of $\Sigma$, and their Hopf differentials are $2i\Phi$ and $-2i\Phi$, respectively, where $\Phi$ is the Hopf differential of $\widetilde\Sigma$ with respect to a conformal parameter $z$ positively oriented with respect to $(u,v)$.
\end{proposition}

\begin{proof}
Consider the left and right-invariant frames $\{V_1^L,V_2^L,V_3^L\}$ and $\{V_1^R,V_2^R,V_3^R\}$ in Remark~\ref{rmk:Killing-frame}. Besides~\eqref{eqn:relation-L-V}, the isometry $\Phi_2\circ\Phi_3:\Mp\to\Mbcv$ gives the following relation between the coordinates:
\begin{equation}\label{prop:gauss:eqn1}
e^{iz}=\frac{\varrho+2iw}{\sqrt{\varrho^2+4w^2}},\qquad \zeta=x+iy=\frac{(2v+i(2-\varrho))(\varrho+2iw)}{\varrho^2+4w^2},
\end{equation}
with $\varrho=1+u^2+v^2-w^2$ as in~\eqref{eqn:phi3}. We will write
\[\widetilde N=b_1V_1^L+b_2V_2^L+b_3V_3^L=c_1V_1^R+c_2V_2^R+c_3V_3^R.\]
Since $V_2^L+V_3^L=\partial_v+\partial_w$ and $V_2^R-V_3^R=\partial_v-\partial_w$, a direct computation gives
\begin{align*}
b_1&=\frac{u\widetilde f_u-(v+w)(1-\widetilde f_v)}{u\widetilde\omega},& b_2-b_3&=\langle\widetilde N,\partial_v+\partial_w\rangle=-\frac{1-\widetilde f_v}{u\widetilde\omega},\\
c_1&=\frac{u\widetilde f_u+(v-w)(1+\widetilde f_v)}{u\widetilde\omega},& c_2+c_3&=\langle\widetilde N,\partial_v-\partial_w\rangle=\frac{1+\widetilde f_v}{u\widetilde\omega}.
\end{align*}
Equations~\eqref{eqn:G-right} and~\eqref{eqn:G-left} imply that $\mathcal M\circ\mathcal G^R=\mathcal G^*=\frac{iw_0+\zeta}{1+i\bar\zeta w_0}$, where
\begin{equation}\label{prop:gauss:eqn2}
w_0=\frac{\widetilde N_1+i\widetilde N_2}{1+\widetilde N_3}=-ie^{2iz}\,\frac{b_1+ib_2}{1+b_3}.
\end{equation}
Equations~\eqref{prop:gauss:eqn1} and~\eqref{prop:gauss:eqn2} yield $\frac{iw_0+\zeta}{1+i\bar\zeta w_0}=\frac{c_1+ic_2}{1+c_3}=\mathcal M\bigl(\frac{c_1+i}{c_2+c_3}\bigr)$, whence
\[\mathcal G^R=\frac{c_1+i}{c_2+c_3}=v-w+u\,\frac{\widetilde f_u+i\widetilde\omega}{1+\widetilde f_v}=v-\widetilde f+u\,\frac{N_2+iN_3}{1-N_1},\]
where we have used the duality as in~\eqref{eqn:twin-N}. Concerning the left-invariant Gauss map $\mathcal G^L$, we have $p^{-1}\widetilde N=\sum_jb_j\xi_j=(\begin{smallmatrix}b_1&b_2-b_3\\b_2+b_3&-b_1\end{smallmatrix})$. Therefore,
\[\mathcal G^L=\frac{b_1-i}{b_2-b_3}=v+w+u\,\frac{i\widetilde\omega-\widetilde f_u}{1-\widetilde f_v}=v+\widetilde f+u\,\frac{iN_3-N_2}{1+N_1}=v+\widetilde f-u\,\frac{1-N_1}{N_2+iN_3}.\]

The harmonicity of $\mathcal G^R$ and $\mathcal G^L$ and their Hopf differentials follow from~\cite[Prop.~3.1 and Rmk.~3.4]{AAW}, since the duality is conformal, up to orientation conventions (note that the Hopf differential of a surface in~\cite{AAW} is twice ours).
\end{proof}

\begin{remark}\label{rmk:GR-GL}
Observe that~\eqref{eqn:G} shows that $\mathcal G^L$ is obtained from $\mathcal G^R$ by changing $(f,\widetilde f)$ into $(-f,-\widetilde f)$, because $(N_1,N_2,N_3)$ becomes $(-N_1,-N_2,N_3)$. In other words, $\mathcal G^L$ is the map $\mathcal G^R$ of the minimal graph $w=-f(u,v)$, whose dual is $w=-\widetilde f(u,v)$ by~\eqref{eqn:twin}, and whose induced metric is that of $\Sigma$. This confirms that its Hopf differential is $-2i\Phi$ since the isometry $(u,v,w)\mapsto(u,v,-w)$ of $\Mp$ reverses both the orientation and the time orientation, so it changes $\Phi$ into $-\Phi$.
\end{remark}

We will now deal with the expression of $\Phi$ in a minimal graph $w=f(u,v)$ in $\Sol$, not necessarily entire, given by a conformal parametrization $X$ whose conformal parameter $z$ is positively oriented with respect to $(u,v)$, so that $N$ is the upward-pointing unit normal. We shall also consider $A_i=\langle X_z,E_i\rangle$ for $i\in\{1,2,3\}$, in the frame given by~\eqref{eqn:sol-frame}. Since the duality is conformal and the metric $u^{-2}(\df u^2+\df v^2-\df w^2)$ is conformally flat, the Hopf differential of the dual graph $w=\widetilde f(u,v)$ is $u^{-1}$ times that of the same graph in $\L^3$, that is,
\[\Phi=-\frac{\partial_z(\widetilde f_u)\,u_z+\partial_z(\widetilde f_v)\,v_z}{u\,\widetilde\omega}\,\df z^2=\frac{A_2\,\partial_zN_1-A_1\,\partial_zN_2}{N_3}\,\df z^2,\]
where we have used~\eqref{eqn:twin-N}, as well as $u_z=uA_1$ and $v_z=uA_2$ (note that $X_z=\frac{u_z}{u}E_1+\frac{v_z}{u}E_2+uw_z E_3$). Since $\Sigma$ is minimal, we have that $\overline\nabla_{X_z}N=-\frac{P}{\rho}X_{\bar z}$, where $P\,\df z^2$ is the Hopf differential of $X$, i.e., $P=\langle\overline\nabla_{X_z}X_z,N\rangle$, and $\rho=\langle X_z,X_{\bar z}\rangle$. Therefore, we can employ the Levi-Civita connection in~\eqref{eqn:nabla-sol} to obtain
\[\partial_zN_1=-\tfrac{P}{\rho}\bar A_1-A_2N_2+A_3N_3,\qquad \partial_zN_2=-\tfrac{P}{\rho}\bar A_2+A_2N_1.\]
The identity $\langle X_z,N\rangle=0$ yields $A_1N_1+A_2N_2+A_3N_3=0$ and the third coordinate of the identity $X_z\times X_{\bar z}=i\rho N$ yields $A_1\bar A_2-A_2\bar A_1=i\rho\,N_3$, whence $A_2\,\partial_zN_1-A_1\,\partial_zN_2=N_3(iP+2A_2A_3)$, so the expression~\eqref{eqn:Q-Sol} is verified.

Finally, $\Phi$ coincides, up to the factor $-2i$, with the holomorphic quadratic differential of Daniel and Mira~\cite{DM13}. By~\eqref{eqn:sol-frame}, their canonical frame $(e^{-x_3}\partial_{x_1},e^{x_3}\partial_{x_2},\partial_{x_3})$, see~\cite[\S2.1]{DM13}, is $(E_2,E_3,-E_1)$, so their orientation is opposite to ours and, for the same conformal parameter $z$, their unit normal, Hopf differential and coordinates of $X_z$ are $-N$, $-P\,\df z^2$ and $(A_2,A_3,-A_1)$. Hence~\eqref{eqn:Q-Sol} reads $\Phi=(2A_1A_2-iP)\,\df z^2$ in their notation. For minimal surfaces, substituting the expressions of $A_1$, $A_2$ and $P$ in terms of their Gauss map $g$ given by~\cite[(3.7), (3.12) and Rmk.~3.7]{DM13} with $H=0$, the terms in $g_z^2$ cancel out and we get $\Phi=-2i\,Q^*\df z^2$, where $Q^*\df z^2=\frac{g_z\bar g_z}{g^2-\bar g^2}\,\df z^2$ is the holomorphic differential given in~\cite[p.~13]{DM13}.

\section{Classification results and explicit examples}\label{sec:examples}

In this section we establish some classification results for entire minimal graphs in $\Sol$ and construct several explicit examples illustrating Theorems~\ref{thm:main} and~\ref{thm:harmonic}. We also show that the construction in Theorem~\ref{thm:main} does not exhaust the family of entire minimal graphs in $\Sol$. We will start with a lemma that relates lightlike segments in the Lipschitz extension to $\{u=0\}$ in $\Mp$ with infinite asymptotic values in $\{u=0\}$ in $\Sol$.

\begin{lemma}\label{lem:infinite-values}
	Let $\widetilde\Sigma\subset\AdS$ be a complete maximal surface such that $\widetilde\Sigma\cap\Omega\neq\emptyset$. The associated entire graph $w=\widetilde f(u,v)$ in $\Mp$ can be extended as a $1$-Lipschitz function to $\{u=0\}$. If $\widetilde f(0,v)=\epsilon v+c$ for all $v$ in some open interval $J\subseteq\R$, where $\epsilon=\pm 1$ and $c\in\mathbb{R}$, then the dual minimal graph $w=f(u,v)$ in $\Sol$ satisfies $f(u,v)\to -\epsilon\infty$ as $u\to 0$ locally uniformly with respect to $v\in J$.
\end{lemma}

\begin{proof}
Since the spacelike condition reads $|\nabla\widetilde f|<1$ in $\Mp$, the $1$-Lipschitz extension follows directly. By means of the twin relations~\eqref{eqn:twin}, we have $\lim_{u\to0}u^2f_u=\lim_{u\to0}\widetilde\omega^{-1}\widetilde f_v$.
The result then follows if we show that $\widetilde f_v\to\epsilon$ as $u\to0$.
		
Since the principal curvatures of $\widetilde\Sigma$ are bounded in absolute value by $1$ (see~\cite[Thm.~A.0.1]{Treb24}), we have the inequality $|\widetilde{\mathrm{II}}_{22}|\leq\widetilde{\mathrm{I}}_{22}$ for the coefficients of the fundamental forms in the parametrization $(u,v)\mapsto(u,v,\widetilde f(u,v))$. By means of~\eqref{eqn:nabla-iw}, the inequality reads $|u\widetilde f_{vv}-\widetilde f_u(1-\widetilde f_v^2)|\leq(1-\widetilde f_v^2)\widetilde\omega$. Since $\widetilde f_u$, $\widetilde f_v$ and $\widetilde\omega$ are bounded by the spacelike condition, we conclude that $\widetilde f_{vv}=O(u^{-1})$.
		
On the other hand, the $1$-Lipschitz condition implies that $\widetilde f(u,v)=\widetilde f(0,v)+O(u)$. However, along the lightlike segment we can improve this estimate by comparing the values of $\widetilde f$ at $(u,v)$ and $(0,v\pm\epsilon\delta)$ for any fixed $\delta>0$ such that $[v-\delta,v+\delta]\subset J$. Indeed, using $\widetilde f(0,v\pm\epsilon\delta)=\widetilde f(0,v)\pm\delta$, we obtain
\[|\widetilde f(u,v)-\widetilde f(0,v)|\leq\sqrt{u^2+\delta^2}-\delta=\frac{u^2}{\sqrt{u^2+\delta^2}+\delta}\leq \frac{u^2}{2\delta}.\]
Therefore, $\widetilde f(u,v)=\epsilon v+c+O(u^2)$ as $u\to0$, locally uniformly with respect to $v\in J$. For any fixed $u>0$, applying the mean value theorem to $\widetilde f$ and $\widetilde f_v$ with respect to the second variable, we get
\begin{align*}
	\widetilde f(u,v+h)-\widetilde f(u,v)
	&=h\widetilde f_v(u,\xi)=h\bigl(\widetilde f_v(u,v)+(\xi-v)\widetilde f_{vv}(u,\eta)\bigr),
\end{align*}
where $v<\eta<\xi<v+h$. Since $\widetilde f(u,v)=\epsilon v+c+O(u^2)$, we deduce that
\[\epsilon h+O(u^2)=h\widetilde f_v(u,v)+O(\tfrac{h^2}{u}),\]
whence $\widetilde f_v(u,v)=\epsilon+O(\frac{u^2}{h}+\frac{h}{u})$. 
		
Taking $h=u^{3/2}$, both error terms tend to zero, so $\widetilde f_v\to\epsilon$ and hence $\widetilde\omega\to0$ as $u\to0$, locally uniformly on $v\in J$. Therefore, $u^2f_u\to\epsilon\infty$ and, integrating with respect to $u$, we conclude that $f(u,v)\to-\epsilon\infty$ locally uniformly on $v\in J$.
\end{proof}

\subsection{Parabolic entire minimal graphs}\label{sec:parabolic-examples}

Next result characterizes a large class of parabolic entire minimal graphs in $\Sol$.

\begin{theorem}\label{thm:parabolic-boundary}
For any non-empty finite set of real numbers $v_1<\cdots<v_n$, there exists a parabolic entire minimal graph $\Sigma\subset\Sol$ with non-zero polynomial quadratic differential $\Phi$ whose asymptotic boundary in $\{u=0\}$ consists of the straight lines $\{(0,v_j,w):w\in\R\}$, $1\leq j\leq n$. Such a graph is unique up to vertical translations and the reflection $(u,v,w)\mapsto (u,v,-w)$. Moreover, $\Phi$ has degree $\lfloor\frac{n-1}{2}\rfloor$.
\end{theorem}

\begin{proof}
Let $\varphi:\R\to\R$ be a continuous piecewise affine function with alternating slopes $1$ and $-1$ on the interval components of $\R\setminus\{v_1,\ldots,v_n\}$. We will construct a lightlike polygon $\Delta$ containing $p_\infty$ whose intersection with the Minkowski plane bounding $\Mp$ is the graph of $\varphi$.
	
Taking limits in the expressions of $\Phi_1$ and $\Phi_4$, we find that the lightlike coordinates $a=\theta-t$ and $b=\theta+t$ introduced before Proposition~\ref{prop:position} are related to the coordinates $(v,w)$ of the Minkowski plane by $v-w=-\cot(\tfrac{a}{2})$ and $v+w=-\cot(\tfrac{b}{2})$. In particular, the graph of $\varphi$ corresponds to a monotone polygonal curve in the square with vertices lying on the curves $\cot(\frac{a}{2})+\cot(\frac{b}{2})=-2v_j$, $1\leq j\leq n$.
	
Completing this polygonal curve along the sides of the square so that it passes through $p_\infty$, we obtain a lightlike polygon $\Delta$ with $n+3$ or $n+2$ vertices, depending on whether $n$ is odd or even, respectively (see Figure~\ref{fig:polygonal-square}).
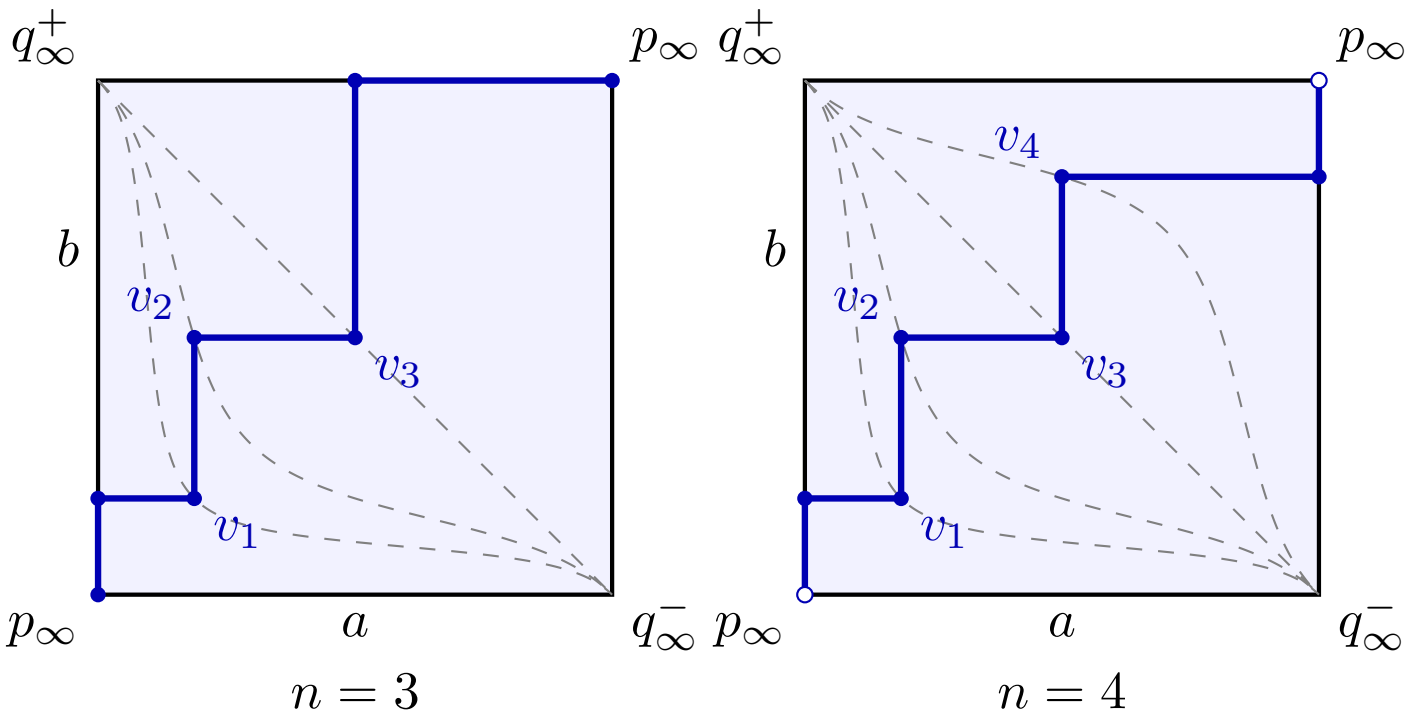
\begin{figure}[ht]
	\centering
	\begin{tikzpicture}[scale=0.85]
		\pgfmathsetmacro{\A}{2+atan(-1.5)/45}
		\pgfmathsetmacro{\B}{2+atan(1.5)/45}
		\foreach \n/\shift in {3/0,4/5.5}{
			\begin{scope}[xshift=\shift cm]
				\fill[blue!5] (0,0) rectangle (4,4);
				\draw[thick] (0,0) rectangle (4,4);
				\foreach \j in {1,...,\n}{
					\pgfmathsetmacro{\vj}{-1.5+0.75*(\j-1)}
					\draw[gray,dashed,samples=150,domain=0.01:3.99,smooth,variable=\x] (0,4)--plot ({\x},{2+atan(2*\vj+cos(45*\x)/sin(45*\x))/45})--(4,0);
				}
				\draw[blue!70!black,very thick] (0,0)--(0,\A)--(\A,\A)--(\A,2)--(2,2);
				\ifnum\n=3
				\draw[blue!70!black,very thick] (2,2)--(2,4)--(4,4);
				\fill[blue!70!black] (2,4) circle (1.7pt);
				\fill[blue!70!black] (0,0) circle (1.7pt);
				\fill[blue!70!black] (4,4) circle (1.7pt);
				\else
				\draw[blue!70!black,very thick] (2,2)--(2,\B)--(4,\B)--(4,4);
				\fill[blue!70!black] (2,\B) circle (1.7pt) node[above left] {$v_4$};
				\fill[blue!70!black] (4,\B) circle (1.7pt);
				\draw[blue!70!black,fill=white] (0,0) circle (1.7pt);
				\draw[blue!70!black,fill=white] (4,4) circle (1.7pt);
				\fi
				\fill[blue!70!black] (0,\A) circle (1.7pt);
				\fill[blue!70!black] (\A,\A) circle (1.7pt) node[below right] {$v_1$};
				\fill[blue!70!black] (\A,2) circle (1.7pt) node[above left] {$v_2$};
				\fill[blue!70!black] (2,2) circle (1.7pt) node[below right] {$v_3$};
				\node[below left] at (0,0) {$p_\infty$};
				\node[above right] at (4,4) {$p_\infty$};
				\node[above left] at (0,3.98) {$q_\infty^+$};
				\node[below right] at (4,0.15) {$q_\infty^-$};
				\node[below] at (2,0) {$a$};
				\node[left] at (0,2.7) {$b$};
				\node at (2,-0.75) {$n=\n$};
			\end{scope}
		}
	\end{tikzpicture}
	\caption{Construction of the lightlike polygon $\Delta$ in the square for $n=3$ (left) and $n=4$ (right). The dashed curves correspond to the straight lines $v=v_j$ in the Minkowski plane.}
	\label{fig:polygonal-square}
\end{figure}
	By~\cite[\S3.3]{Tam19}, $\Delta$ bounds a unique complete maximal graph $\widetilde\Sigma\subset\AdS$ conformally equivalent to $\C$ whose Hopf differential is a polynomial of degree $\lfloor\frac{n-1}{2}\rfloor$. Since $p_\infty\in\Delta$, the dual entire minimal graph $\Sigma\subset\Sol$ is parabolic (see Remark~\ref{rmk:conformal-type}) with quadratic differential $\Phi$ of the same degree by Theorem~\ref{thm:harmonic}.
	
	Let $w=\widetilde f(u,v)$ and $w=f(u,v)$ be the graphs defining $\widetilde\Sigma$ and $\Sigma$ in $\Mp$ and $\Sol$, respectively, so that $\widetilde f(0,v)=\varphi(v)$. Lemma~\ref{lem:infinite-values} implies that $f$ takes alternating $\pm\infty$ boundary values on the intervals determined by $v_1,\ldots,v_n$, which yields the asymptotic straight lines $\{(0,v_j,w):w\in\R\}\subset\{u=0\}$.
	
	As for uniqueness, the maximal dual of any other graph satisfying the hypotheses of the theorem is parabolic with non-zero polynomial Hopf differential, hence complete by~\cite[Prop.~3.9]{Tam19}. By~\cite[Prop.~3.10 and \S3.3]{Tam19}, its asymptotic boundary is a lightlike polygon determined by the above construction up to vertical translations and reflections in $\Mp$. The result then follows from~\cite[Thm.~B]{Tam19}.
\end{proof}

\subsubsection{Explicit parabolic examples}

A \emph{Barbot surface} is a complete flat maximal surface described by the algebraic equations
\begin{equation}\label{eqn:barbot}
	x_3^2-x_2^2=x_4^2-x_1^2=\tfrac12
\end{equation}
in the quadric $\Hq$, see~\cite[\S3.3]{Tam19}. These equations define four connected components in $\Hq$, which can be described in the cylinder model $\Mcyl$ by means of $\Phi_1$ as the entire graphs $z=\pm z_0(x,y)$ and $z=\pm(\pi-z_0(x,y))$, up to vertical translations by integer multiples of $2\pi$, where
\[z_0(x,y)=\frac{\pi}{4}+\frac12\arcsin\left(\frac{4(x^2-y^2)}{(1+x^2+y^2)^2}\right).\]
Since~\eqref{eqn:barbot} implies that either $x_3>|x_2|$ or $x_3<-|x_2|$, the graphs $z=\pm z_0(x,y)$ are entirely contained in $\Omega$, whereas the other two are disjoint from $\Omega$.
\begin{figure}[ht]
	\centering
	\includegraphics[width=\textwidth]{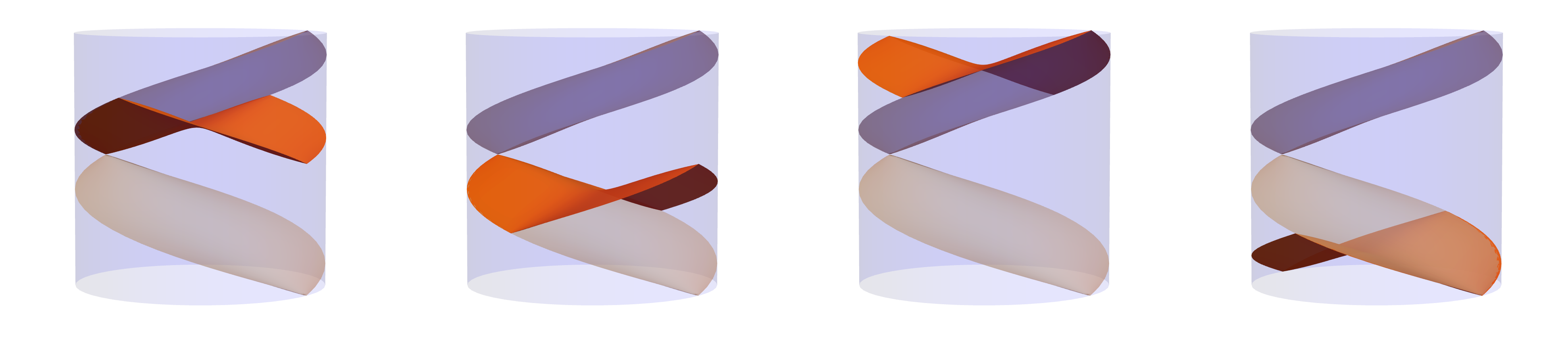}
	\caption{From left to right, the four components $z=z_0$, $z=-z_0$, $z=\pi-z_0$ and $z=z_0-\pi$ of the solution set of~\eqref{eqn:barbot} in the cylinder model $\Mcyl$, together with the degenerate surfaces $P_\pm$ bounding $\Omega$.}\label{fig:barbot-components}
\end{figure}

\begin{figure}[ht]
	\centering
	\includegraphics[width=0.65\textwidth]{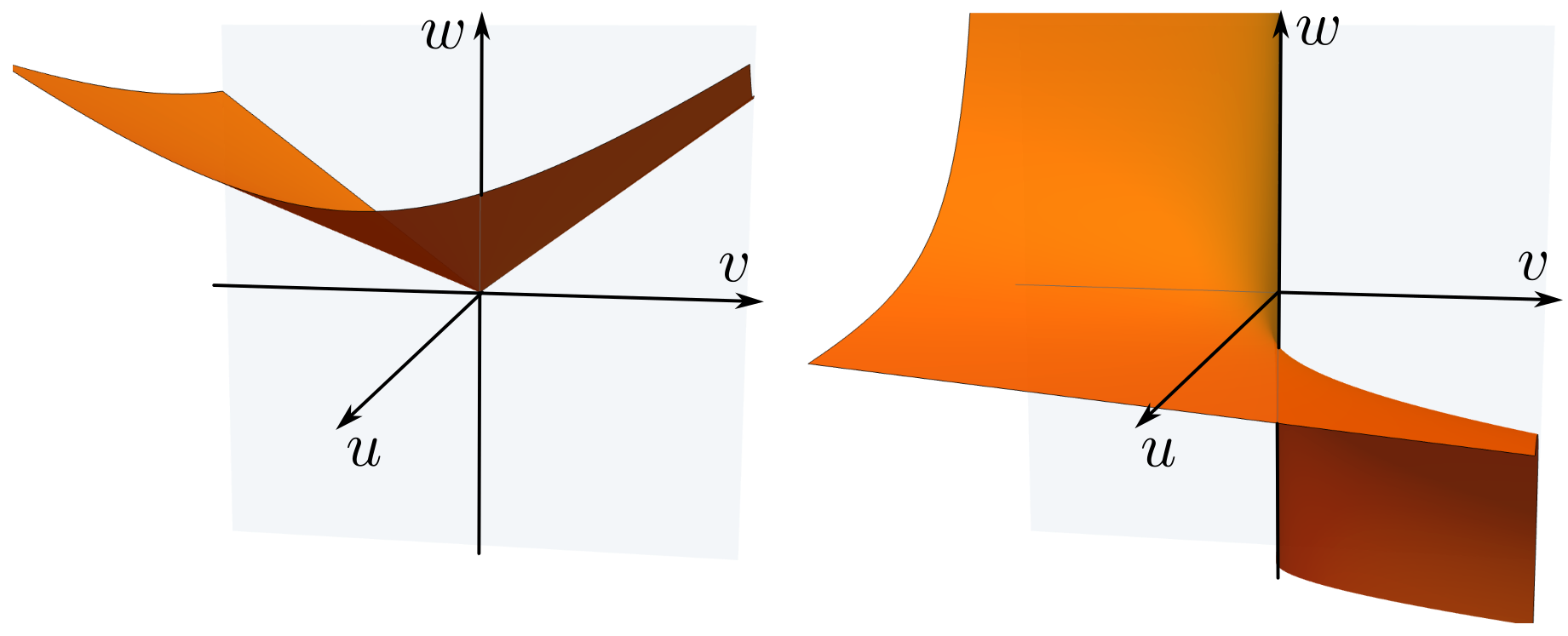}
	\caption{The Barbot component $w=(v^2+\tfrac{1}{2}u^2)^{1/2}$ in the Poincaré model $\Mp$ (left) and its dual parabolic entire minimal graph $w=-v/u^2$ in $\Sol$ (right).}
	\label{fig:barbot-duality}
\end{figure}

Using the embedding $\Phi_4$ given in~\eqref{eqn:Phi4}, the algebraic equations~\eqref{eqn:barbot} reduce to $w^2-v^2=\frac{1}{2}u^2$. Hence, the two Barbot surfaces contained in $\Omega$ are described in the Poincaré model $\Mp$ by the entire graphs $\widetilde f_\pm(u,v)=\pm(v^2+\tfrac12u^2)^{1/2}$ and a direct computation using the twin relations~\eqref{eqn:twin} shows that their minimal duals in $\Sol$ are given, up to vertical translations, by $f_\pm(u,v)=\mp\frac{v}{u^2}$. Observe that this is the parabolic surface in Theorem~\ref{thm:parabolic-boundary} for $n=1$ (see Figure~\ref{fig:barbot-duality}).

\begin{figure}[ht]
	\centering
	\includegraphics[width=0.25\textwidth]{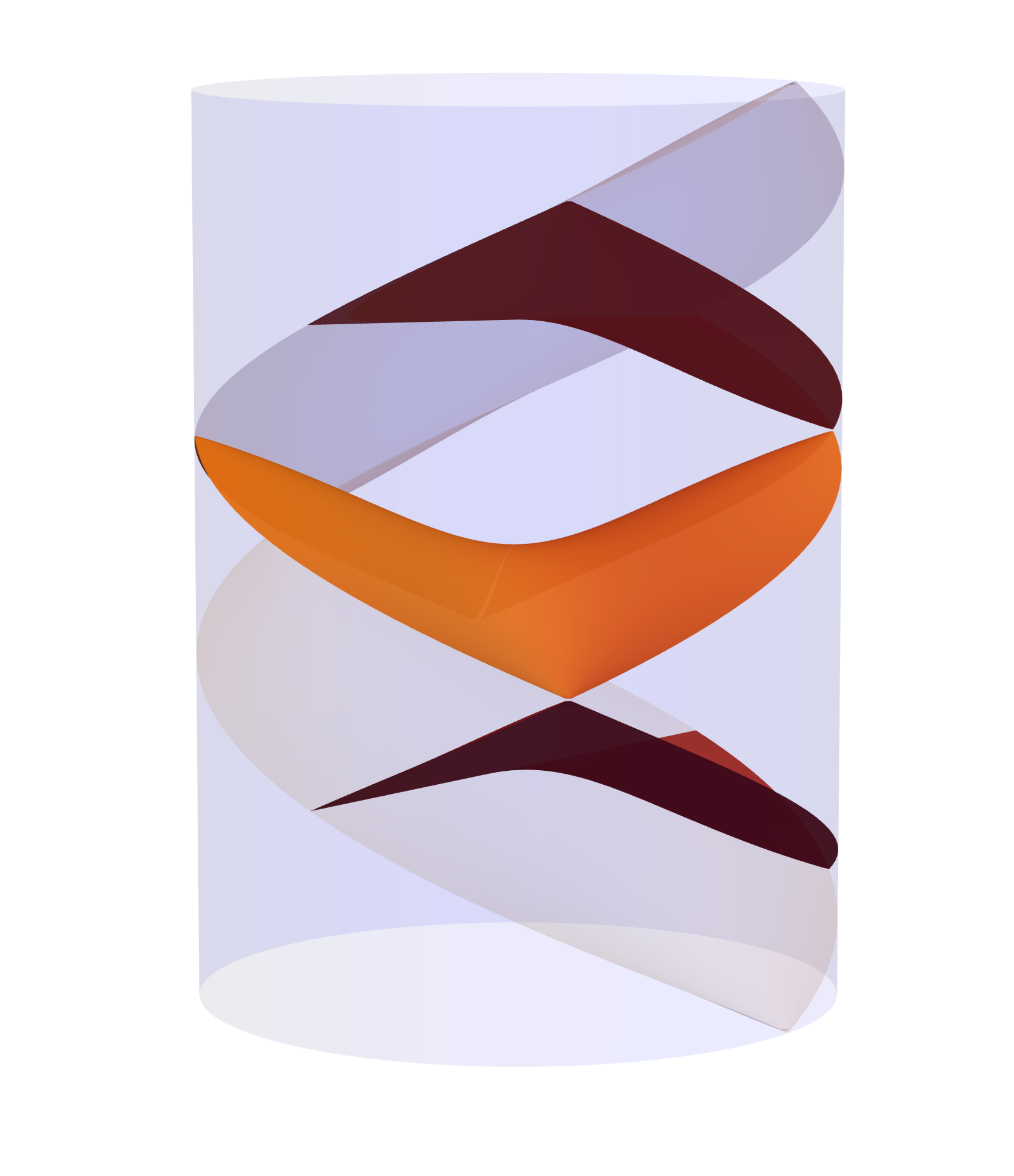}
	\includegraphics[width=0.65\textwidth]{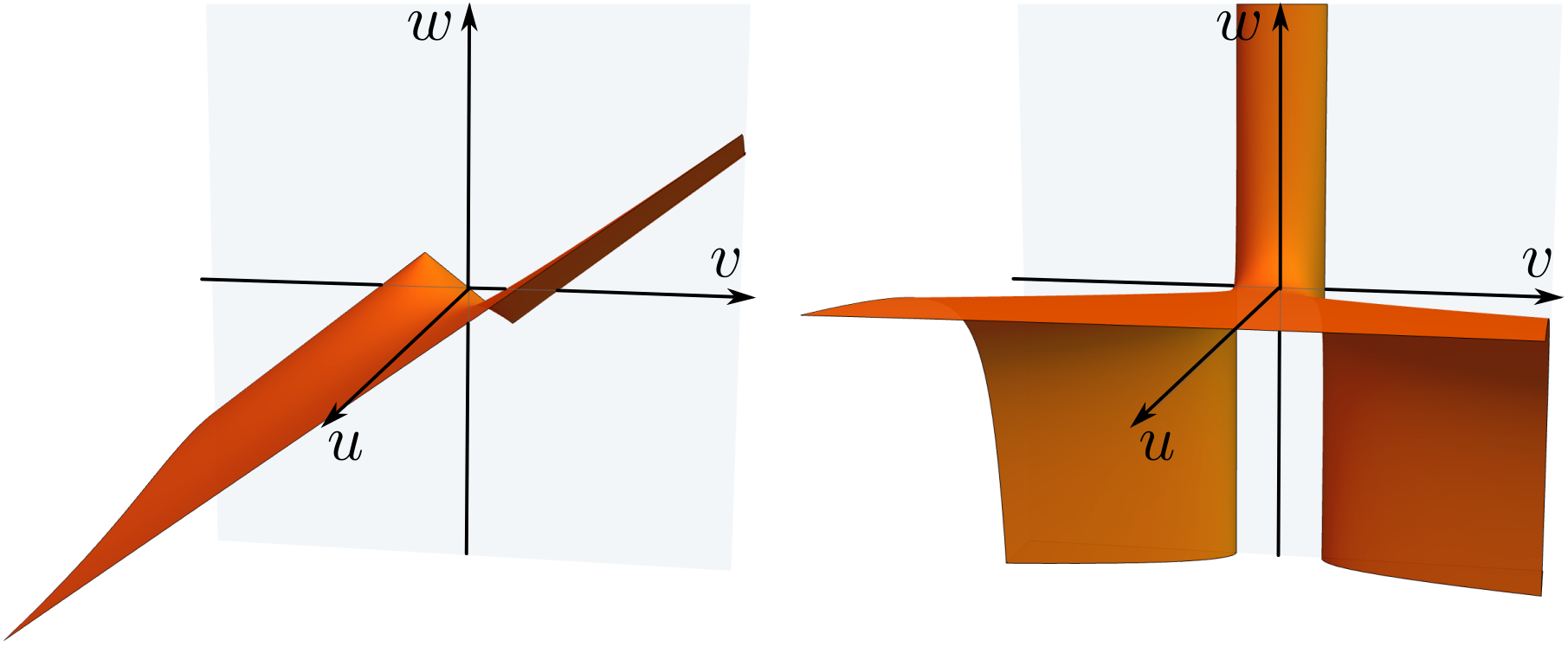}
	\caption{Left: the intersections with $\Omega$ of the three Barbot components transformed by $T_{-\pi/4}$ that meet $\Omega$, in $\Mcyl$. Center: the component entirely contained in $\Omega$, in $\Mp$. Right: its dual parabolic entire minimal graph in $\Sol$.}
	\label{fig:barbot-alpha}
\end{figure}

Let us now consider the family of rotations in $\Hq$ given by
\begin{align*}
T_\alpha(x_1,x_2,x_3,x_4)=
(x_1\cos\alpha+&x_2\sin\alpha,-x_1\sin\alpha+x_2\cos\alpha,\\
&x_3\cos\alpha-x_4\sin\alpha,x_3\sin\alpha+x_4\cos\alpha).
\end{align*}
This is just the flow of the right-invariant vector field $V_3^R(p)=\xi_3\,p$ in $\SL$, see Remark~\ref{rmk:Killing-frame}. In $\Mcyl$, these isometries correspond to certain Euclidean helicoidal motions about the $z$-axis, whence the asymptotic boundaries of the four Barbot surfaces slide along the lightlike rulings of $\partial_\infty\mathbb{D}\times\R$ in $\Mcyl$. One of the Barbot components remains entirely contained in $\Omega$, another one remains disjoint from $\Omega$, and the other two intersect $\Omega$ properly (the component entirely contained in $\Omega$ lies between the latter two, see Figure~\ref{fig:barbot-alpha}).

Substituting the coordinates of $T_{-\alpha}\circ\Phi_4$ into the algebraic equations~\eqref{eqn:barbot} and setting $k=-\cot(2\alpha)$, we obtain
\begin{equation}\label{eqn:barbot-cubic}
	w^3-(v+2k)w^2-(1+u^2+v^2)w+v(u^2+v^2+2kv-1)+ku^2=0.
\end{equation}
This cubic equation in $w$ has three distinct real roots for every $(u,v)\in(0,+\infty)\times\R$, each of which defines an entire graph in $\Mp$. Moreover, the intermediate root corresponds to the Barbot component entirely contained in $\Omega$.

For simplicity, consider the case $\alpha=-\frac{\pi}{4}$, for which~\eqref{eqn:barbot-cubic} reduces to
\[w^3-vw^2-(1+u^2+v^2)w+v(u^2+v^2-1)=0.\]
Setting the new coordinates
\[\rho=\sqrt{3+3u^2+4v^2},\qquad \theta=\frac13\arccos\left(\frac{v(18-9u^2-8v^2)}{\rho^3}\right)-\frac{2\pi}{3},\]
Cardano's formulas imply that the Barbot surface entirely contained in $\Omega$ is described in the Poincaré model by the graph of the function
\begin{equation}\label{eqn:barbot-explicit}
	\widetilde f(u,v)=\tfrac{1}{3}(v+2\rho\cos\theta).
\end{equation}
A direct computation using the twin relations~\eqref{eqn:twin} shows that its minimal dual in $\Sol$ is given, up to vertical translations, by the graph of the function
\begin{equation}\label{eqn:desmonts-explicit}
	f(u,v)=\frac{9+4\rho^2\cos^2\theta+16v\rho\cos\theta-20v^2}{36u^2}
	-\frac14\log\left(\frac{9-4(v-\rho\cos\theta)^2}{9u^2}\right).
\end{equation}

This corresponds to the case $n=2$ in Theorem~\ref{thm:parabolic-boundary}, with $v_1=-\frac12$ and $v_2=\frac12$ (see Figure \ref{fig:barbot-alpha}, center and right). We can now attain any other values of the pair $(v_1,v_2)$ with $v_1<v_2$ by the action of the Killing fields $X_1$ and $X_3$ ($X_2$ is just a vertical translation). The uniqueness in Theorem~\ref{thm:parabolic-boundary} yields the following result.

\begin{corollary}\label{coro:constant-differential}
A parabolic entire minimal graph in $\Sol$ has constant quadratic differential $\Phi$ if and only if it is congruent to 
\[w=\frac{v}{u^2},\qquad\text{or}\qquad w=f(u,v)\text{ given by Equation~\eqref{eqn:desmonts-explicit}}.\]
\end{corollary}

\begin{remark}
	The surface given by~\eqref{eqn:desmonts-explicit} was already constructed by Desmonts~\cite[Prop.~20]{Des15} as a limit of his family of minimal catenoids in $\Sol$ as $\alpha\to1$. Since Desmonts provides a global conformal parametrization on $\C$, the resulting entire minimal graph is parabolic. Moreover, by taking the limit as $\alpha\to1$ in~\cite[Eqn.~(13)]{Des15}, we deduce that its quadratic differential $\Phi$ is constant and non-zero. Finally, since his surface is symmetric with respect to the plane $v=0$ (up to translations), it cannot be congruent to the graph of $f(u,v)=v/u^2$. Hence, by Corollary~\ref{coro:constant-differential}, it is congruent to the graph given by~\eqref{eqn:desmonts-explicit}.
\end{remark}

\subsection{Hyperbolic entire minimal graphs}\label{sec:hyperbolic-examples}

In contrast to the parabolic case discussed in Theorem~\ref{thm:parabolic-boundary}, we will show that there exist many non-congruent hyperbolic entire minimal graphs in $\Sol$ sharing the same asymptotic boundary, provided that the number of straight lines in the asymptotic boundary is odd.

\begin{corollary}\label{coro:hyperbolic-boundary}
	For any non-empty finite set of real numbers $v_1<\cdots<v_n$ with $n$ odd, there exists a non-parametric family of many pairwise non-congruent hyperbolic entire minimal graphs in $\Sol$ whose asymptotic boundary in the plane $u=0$ consists precisely of the straight lines $\{(0,v_j,w):w\in\R\}$, $1\leq j\leq n$.
\end{corollary}

\begin{proof}
	We proceed as in the proof of Theorem~\ref{thm:parabolic-boundary}, the only difference being the construction of the asymptotic boundary $\Delta$. Recall that, in the lightlike coordinates $(a,b)$, vertical translations in $\Mcyl$ correspond to diagonal translations $(a,b)\mapsto(a-t,b+t)$. Let $\mathcal R=(0,2\pi)^2$ be the square representing the ideal boundary of $\Omega$. As in Figure~\ref{fig:polygonal-square}, we consider the curves $\cot(\frac a2)+\cot(\frac b2)=-2v_j$, $1\leq j\leq n$, and construct a monotone lightlike polygonal arc with vertices lying on these curves, starting at an arbitrary point on the left side of $\mathcal R$. Since $n$ is odd, the polygonal arc ends at the upper side of $\mathcal R$. For $t>0$ small enough, this arc is contained in the translated square $\mathcal R_t=\mathcal R+(-t,t)$, so we can complete it by adding any monotone arcs outside $\mathcal R$ in such a way that the resulting monotone curve joins the lower left and upper right vertices of $\mathcal R_t$ (see Figure~\ref{fig:hyperbolic-polygon}).
	\begin{figure}[ht]
		\centering
		\begin{tikzpicture}[scale=1.1]
			
			\pgfmathsetmacro{\vone}{-0.5*(cot(45*1)+cot(45*1.8))}
			\pgfmathsetmacro{\vtwo}{-0.5*(cot(45*1)+cot(45*2.7))}
			\pgfmathsetmacro{\vthree}{-0.5*(cot(45*2.2)+cot(45*2.7))}
			
			\draw[thick] (0,0) rectangle (4,4);
			\draw[thick,dashed] (-1,1) rectangle (3,5);
			
			\foreach \v in {\vone,\vtwo,\vthree}{
				\draw[gray,dashed,domain=0.01:3.99,samples=150,smooth] plot (\x,{atan2(1,-2*\v-cot(45*\x))/45});
			}
			
			\draw[blue!70!black,thick] (0,1.8)--(1,1.8)--(1,2.7)--(2.2,2.7)--(2.2,4);
			
			\draw[red!70!black,thick] (-1,1)--(-1,1.4)--(-0.5,1.4)--(-0.5,1.8)--(0,1.8);
			\draw[red!70!black,thick] (2.2,4)--(2.2,4.35)--(2.65,4.35)--(2.65,5)--(3,5);
			
			\fill[blue!70!black] (1,1.8) circle (1.7pt) node[below right] {$v_1$};
			\fill[blue!70!black] (1,2.7) circle (1.7pt) node[above left] {$v_2$};
			\fill[blue!70!black] (2.2,2.7) circle (1.7pt) node[below right] {$v_3$};
			
			\foreach \p in {(-1,1),(-1,1.4),(-0.5,1.4),(-0.5,1.8),(2.2,4.35),(2.65,4.35),(2.65,5),(3,5)}{
				\fill[red!70!black] \p circle (1.7pt);
			}
			
			\node[below left] at (0,0) {$p_\infty$};
			\node[above right] at (4,4) {$p_\infty$};
			\node[above left] at (0,4) {$q_\infty^+$};
			\node[below right] at (4,0) {$q_\infty^-$};
			
			\node[below left] at (-1,1) {$p_\infty'$};
			\node[above right] at (3,5) {$p_\infty'$};
			
			\node[below] at (2,0) {$a$};
			\node[left] at (0,3.3) {$b$};
			
		\end{tikzpicture}
		\caption{Construction of a lightlike polygon for $n=3$. The dashed square $\mathcal R_t$ is obtained from $\mathcal R$ by a vertical translation in $\Mcyl$. The blue polygonal arc has the three prescribed vertices, whereas the red polygonal arcs complete it to a lightlike polygon passing through $p_\infty'$ but not through $p_\infty$.}
		\label{fig:hyperbolic-polygon}
	\end{figure}
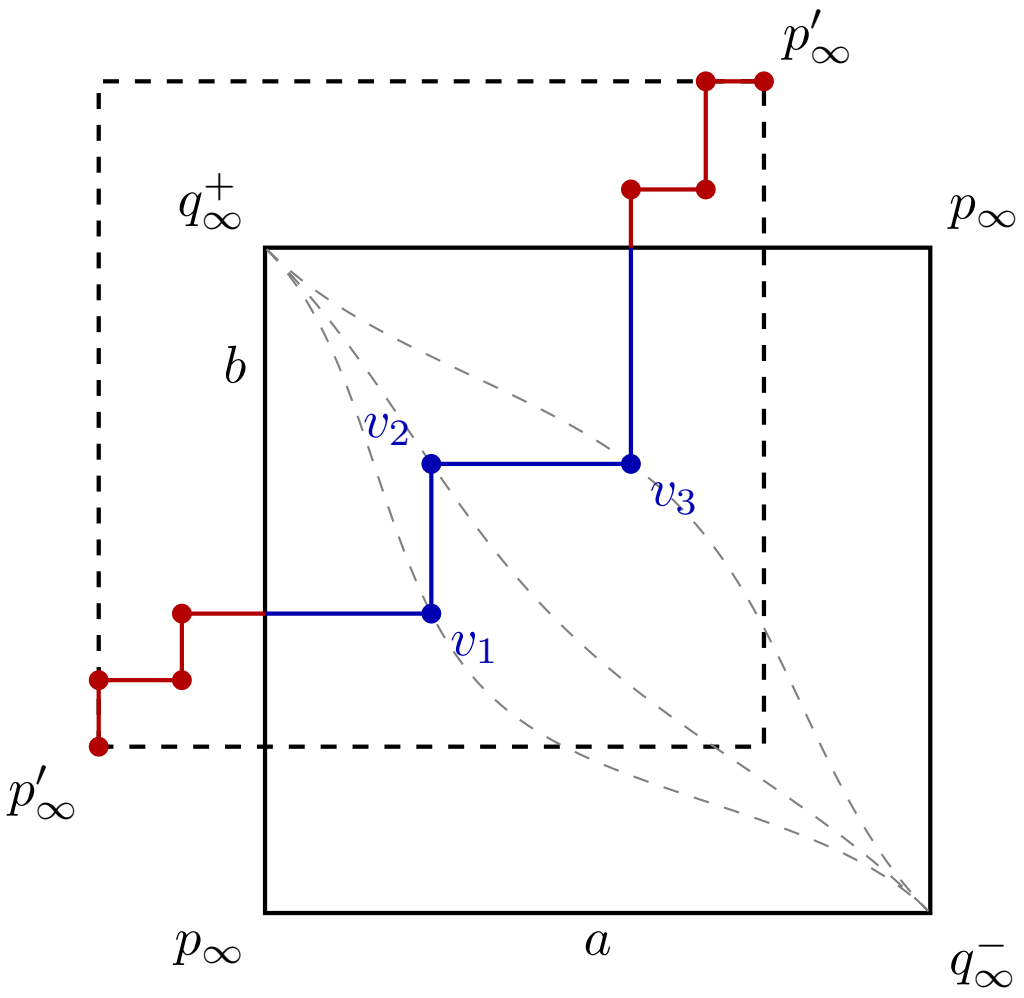
	
	By the work of Trebeschi~\cite[Thms.~A and~B]{Treb24}, the resulting monotone curve $\Delta$ bounds a unique complete maximal graph $\widetilde\Sigma\subset\AdS$. Since $p_\infty\notin\Delta$ and $\Delta$ intersects $\partial_\infty\Omega$, the dual of $\widetilde\Sigma\cap\Omega$ is a hyperbolic entire minimal graph in $\Sol$ by Remark~\ref{rmk:conformal-type}. Now, by Lemma~\ref{lem:infinite-values}, its asymptotic boundary in the plane $u=0$ consists precisely of the straight lines $\{(0,v_j,w):w\in\R\}$ with $1\leq j\leq n$.
	
	Notice that we can construct uncountably many such curves $\Delta$ outside $\mathcal R$ without modifying their intersection with $\mathcal R$. Choosing lightlike polygons with different numbers of vertices already gives a countably infinite family of non-congruent complete maximal graphs in $\AdS$, whereas allowing arbitrary monotone completions yields an uncountable family, even up to ambient isometries. By Theorem~\ref{thm:main}, their minimal duals are pairwise non-congruent by isometries of $\Sol$ preserving the Killing submersion structure. Since these isometries form a subgroup of index two in $\Iso(\Sol)$, we can extract an uncountable family of pairwise non-congruent entire minimal graphs in $\Sol$.
\end{proof}

\begin{remark}
	The above construction does not work if $n$ is even. In this case, the polygonal arc starting at the left side of $\mathcal R$ ends at its right side, so it leaves the translated square $\mathcal R_t$ and cannot be extended to its upper right vertex without violating the monotonicity of the curve. However, this argument does not rule out the possible existence of hyperbolic entire minimal graphs with an even number of straight lines in their asymptotic boundary.
\end{remark}

\subsubsection{Hyperbolic examples arising from Barbot surfaces}

\begin{figure}[ht]
	\centering
	\includegraphics[width=0.65\textwidth]{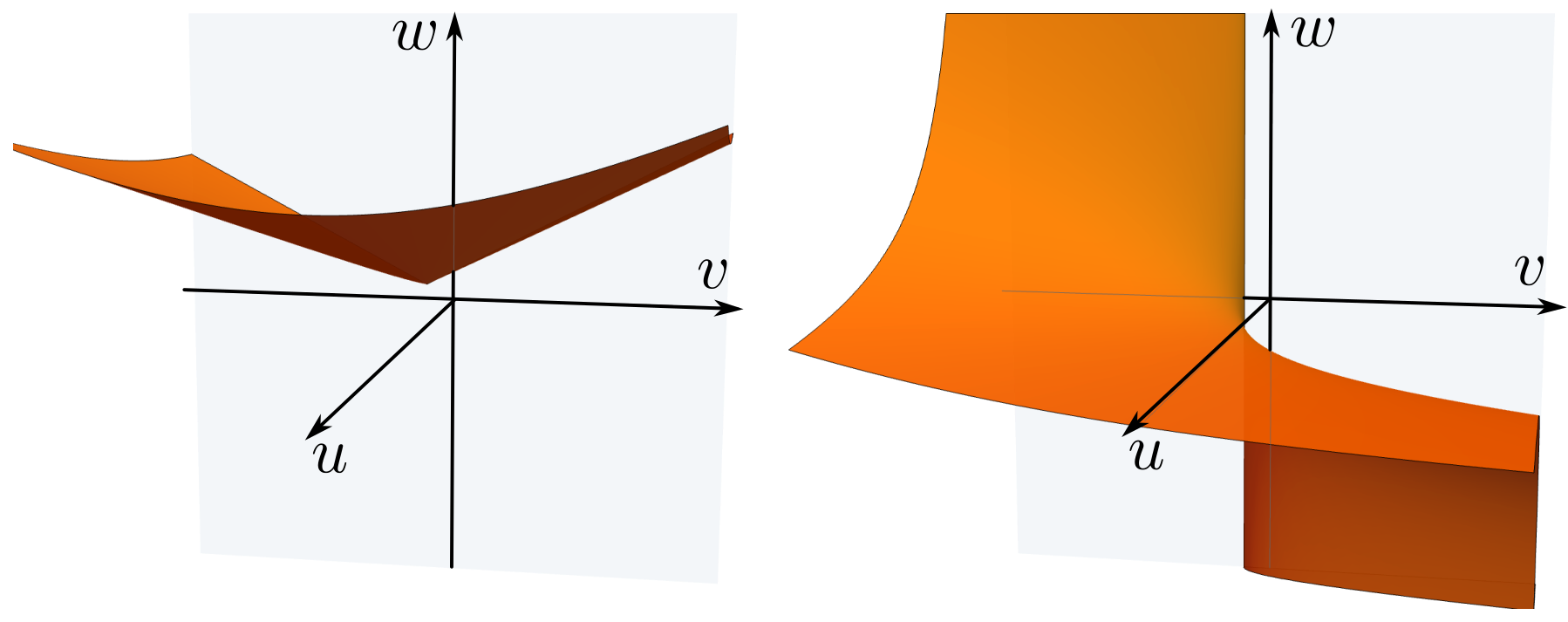}
	\caption{One of the two Barbot components transformed by $T_{-\pi/4}$ that intersect $\Omega$ without being contained in it, depicted in the Poincaré model $\Mp$ (left), and its dual hyperbolic entire minimal graph in $\Sol$ (right).}
	\label{fig:barbot-hyperbolic-duality}
\end{figure}

Let us first consider the other two real roots of the cubic~\eqref{eqn:barbot-cubic}, which describe the intersections with $\Omega$ of two Barbot components which are not entirely contained in $\Omega$. Hence, by Remark~\ref{rmk:conformal-type}, their minimal duals are hyperbolic entire graphs in $\Sol$. We will restrict again to the case $\alpha=-\frac{\pi}{4}$ and use the same notation as in~\eqref{eqn:barbot-explicit}. Cardano's formulas give
\[\widetilde f_\pm(u,v)=\tfrac{1}{3}(v+2\rho\cos(\theta\pm\tfrac{2\pi}{3})).\]
By the twin relations~\eqref{eqn:twin}, we obtain their minimal dual graphs
\begin{align*}
	f_\pm(u,v)&=\frac{20v^2-16v\rho\cos(\theta\pm\frac{2\pi}{3})-4\rho^2\cos^2(\theta\pm\frac{2\pi}{3})-9}{36u^2}\\
	&\quad+\frac14\log\left(\frac{4(v-\rho\cos(\theta\pm\frac{2\pi}{3}))^2-9}{9u^2}\right).
\end{align*}
Only one vertex of the lightlike quadrilateral bounding each of these two Barbot surfaces lies in $\partial_\infty\Omega$ (see Figure~\ref{fig:barbot-alpha}), and hence Lemma~\ref{lem:infinite-values} implies that the asymptotic boundary of their minimal duals in $\{u=0\}$ consists of a single straight vertical line, as illustrated in Figure~\ref{fig:barbot-hyperbolic-duality}.

\begin{remark}\label{rmk:hyperbolic-barbot}
	Notice that $\widetilde f_+(u,v)=-\widetilde f_-(u,-v)$ and hence $f_+(u,v)=f_-(u,-v)$ by Proposition~\ref{prop:isometries}. In particular, the two hyperbolic entire minimal graphs are congruent. Moreover, varying $\alpha$ only gives rise to congruent examples, in both the parabolic and the hyperbolic cases. Indeed, the isometry of $\Mp$ given by
	\begin{equation}\label{rmk:hyperbolic-barbot:eqn1}
	(u,v,w)\mapsto\left(-u\sin(2\alpha),\tfrac{1}{2}\cos(2\alpha)-v\sin(2\alpha),-w\sin(2\alpha)-\tfrac{1}{2}\cos(2\alpha)\right)
	\end{equation}
	(with $-\frac{\pi}{2}<\alpha<0$) transforms the three graphs defined by~\eqref{eqn:barbot-cubic} into the corresponding graphs for $\alpha=-\frac{\pi}{4}$. Since~\eqref{rmk:hyperbolic-barbot:eqn1} preserves the vertical direction, it must belong to the group $G$ spanned by the actions of $X_1,X_2,X_3$, so the corresponding entire minimal duals are congruent in $\Sol$.
\end{remark}

\begin{figure}[ht]
	\centering
	\includegraphics[width=\textwidth]{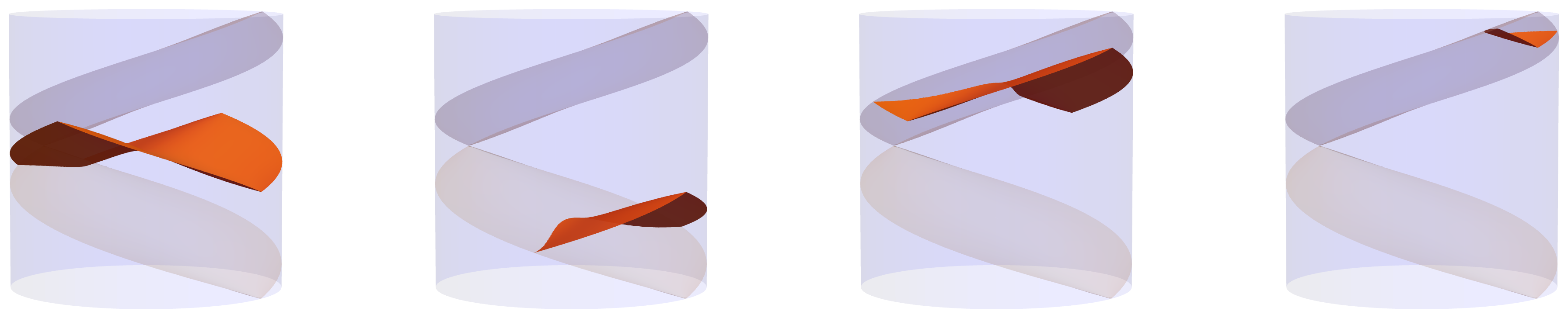}
	\caption{The intersections with $\Omega$ of the four Barbot components transformed by the isometry $S_{\pi/4}$ in $\Mcyl$. Each of them is obtained from the corresponding one in Figure~\ref{fig:barbot-components} by a vertical translation of length $-\frac{\pi}{4}$ modulo $2\pi$.}
	\label{fig:barbot-beta-cylinder} 
\end{figure}

Let us now consider the family of isometries of $\Hq$ given by
\begin{equation}\label{eqn:barbot-translation}
	S_\beta(x_1,x_2,x_3,x_4)=(x_1,x_2,x_3\cos\beta+x_4\sin\beta,-x_3\sin\beta+x_4\cos\beta),
\end{equation}
where $\beta\in(0,\frac{\pi}{2})$. In terms of~\eqref{eqn:killing}, $S_\beta$ is the time-$\beta$ flow of $-\frac12(X_2+X_6)$. In the cylinder model, these isometries correspond to vertical translations of length $-\beta$, as illustrated in Figure~\ref{fig:barbot-beta-cylinder} for $\beta=\frac{\pi}{4}$. Notice that, after such a translation, the four Barbot surfaces intersect $\Omega$ without being entirely contained in it. Hence, their intersections with $\Omega$ are conformally equivalent to $\D$ by Remark~\ref{rmk:conformal-type}, and their minimal duals are hyperbolic entire graphs in $\Sol$.

Plugging the coordinates of $S_{-\beta}\circ\Phi_4$ into the algebraic equations~\eqref{eqn:barbot}, we obtain
\[\left(\frac{\sin\beta}{2}(1+u^2+v^2-w^2)+w\cos\beta\right)^2=v^2+\frac{u^2}{2}.\]
Solving this equation with respect to $w$, we find that the four pieces of the Barbot surfaces contained in $\Omega$ are described in the Poincaré model by the entire graphs
\begin{equation}\label{eqn:barbot-translation-explicit}
	\widetilde f_{\varepsilon_1,\varepsilon_2}(u,v)
	=\frac{\cos\beta-\varepsilon_1\sqrt{1-2\varepsilon_2\sin\beta\sqrt{v^2+\frac{u^2}{2}}+(u^2+v^2)\sin^2\beta}}{\sin\beta},
\end{equation}
where $\varepsilon_1,\varepsilon_2\in\{-1,1\}$. A direct computation using the twin relations~\eqref{eqn:twin} shows that their minimal duals in $\Sol$ are given, up to vertical translations, by
\begin{equation}\label{eqn:barbot-translation-dual}
	f_{\varepsilon_1,\varepsilon_2}(u,v)
	=\varepsilon_1\left[\frac{v}{u^2}\left(\sin\beta\sqrt{v^2+\frac{u^2}{2}}-\varepsilon_2\right)+\frac{\sin\beta}{2}\operatorname{arcsinh}\left(\frac{\sqrt{2}v}{u}\right)\right].
\end{equation}

\begin{figure}[ht]
	\centering
	\includegraphics[width=0.65\textwidth]{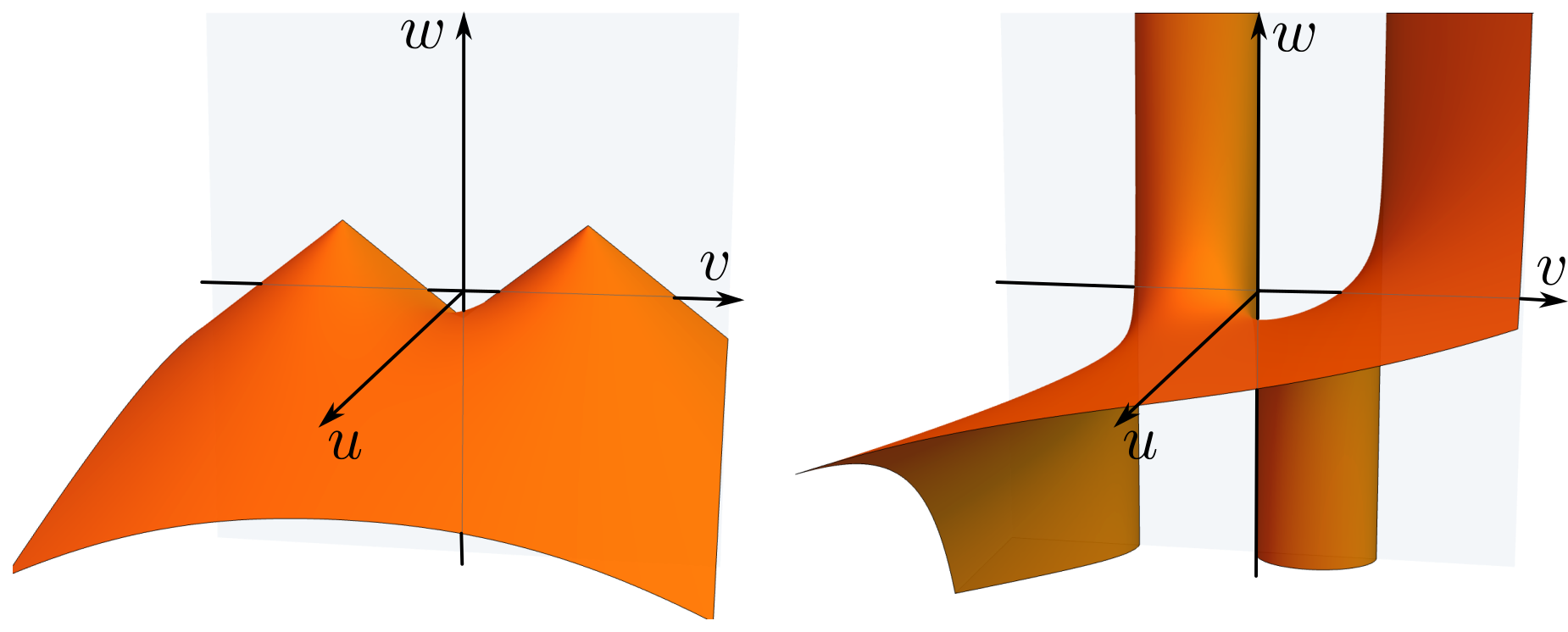}
	\caption{The graph of $\widetilde f_{1,1}$ for $\beta=\frac{\pi}{4}$ in $\Mp$ (left), corresponding to the first Barbot component from the left in Figure~\ref{fig:barbot-beta-cylinder}, and its dual hyperbolic entire minimal graph $f_{1,1}$ in $\Sol$ (right).}
	\label{fig:barbot-beta-duality}
\end{figure}

To the best of our knowledge, the hyperbolic entire minimal graphs arising from the above intersections of Barbot surfaces with $\Omega$ are new explicit examples of entire minimal graphs in $\Sol$.

\subsubsection{Entire minimal graphs with vanishing quadratic differential}\label{sec:Qis0}

By Theorem~\ref{thm:harmonic}, the duals of entire minimal graphs in $\Sol$ with $\Phi\equiv 0$ are contained in totally geodesic spacelike surfaces in $\AdS$. Since these surfaces are conformally equivalent to $\D$, it follows from Remark~\ref{rmk:conformal-type} that all entire minimal graphs with $\Phi\equiv0$ are hyperbolic, i.e., there is no entire parabolic minimal graph in $\Sol$ with $\Phi\equiv0$.

Totally geodesic spacelike surfaces in $\Hq$ are obtained by intersecting the quadric with linear hyperplanes $ax_1+bx_2+cx_3+dx_4=0$, where $a^2+b^2-c^2-d^2<0$. Substituting the coordinates of $\Phi_4$ given in~\eqref{eqn:Phi4} into this equation, we obtain
\begin{equation}\label{eqn:geodesic-general}
	\frac{b+c}{2}(u^2+v^2-w^2)+av+dw+\frac{c-b}{2}=0.
\end{equation}
We distinguish two cases depending on whether $b+c=0$ or $b+c\neq0$, i.e., whether or not the asymptotic boundary of the totally geodesic surface contains $p_\infty$.

If $b+c=0$, Equation~\eqref{eqn:geodesic-general} reduces to $av+dw+c=0$. Since $a^2<d^2$, the corresponding totally geodesic planes in the Poincaré model are described by entire graphs of affine functions of $v$. Up to vertical translations, all these planes can be obtained from the totally geodesic plane $\{x_4=0,\,x_3>0\}$, which corresponds to the slice $z=0$ in the cylinder model, by means of the boosts of $\Hq$ given by
\begin{equation}\label{eqn:geodesic-boost}
	B_t(x_1,x_2,x_3,x_4)=(x_1\cosh t+x_4\sinh t, x_2, x_3,x_1\sinh t+x_4\cosh t),
\end{equation}
where $t\in\R$. In terms of~\eqref{eqn:killing}, $B_t$ is the flow of $X_4$, which corresponds to the boosts~\eqref{eqn:boosts-Mp} in $\Mp$. The image of the totally geodesic plane $\{x_4=0,\,x_3>0\}$ under $B_t$ is given by the equations $\{x_4=x_1\tanh t,\,x_3>0\}$. Notice that $B_t$ preserves the quantity $x_3-x_2$, so the resulting totally geodesic planes are entirely contained in $\Omega$ (see the line after~\eqref{eqn:Phi4}). Using the expressions of $\Phi_1$ and $\Phi_4$, we see that these planes are described in $\Mcyl$ and $\Mp$ by the entire graphs
\[z=\arcsin\left(\frac{2x\tanh t}{1+x^2+y^2}\right)\qquad\text{and}\qquad \widetilde f_t(u,v)=v\tanh t,\]
respectively. A direct computation using the twin relations~\eqref{eqn:twin} shows that their minimal duals in $\Sol$ are given, up to vertical translations, by
\begin{equation}\label{eqn:geodesic-boost-dual}
	f_t(u,v)=-\frac{\sinh t}{u}.
\end{equation}

\begin{figure}[ht]
\centering
\includegraphics[width=0.25\textwidth]{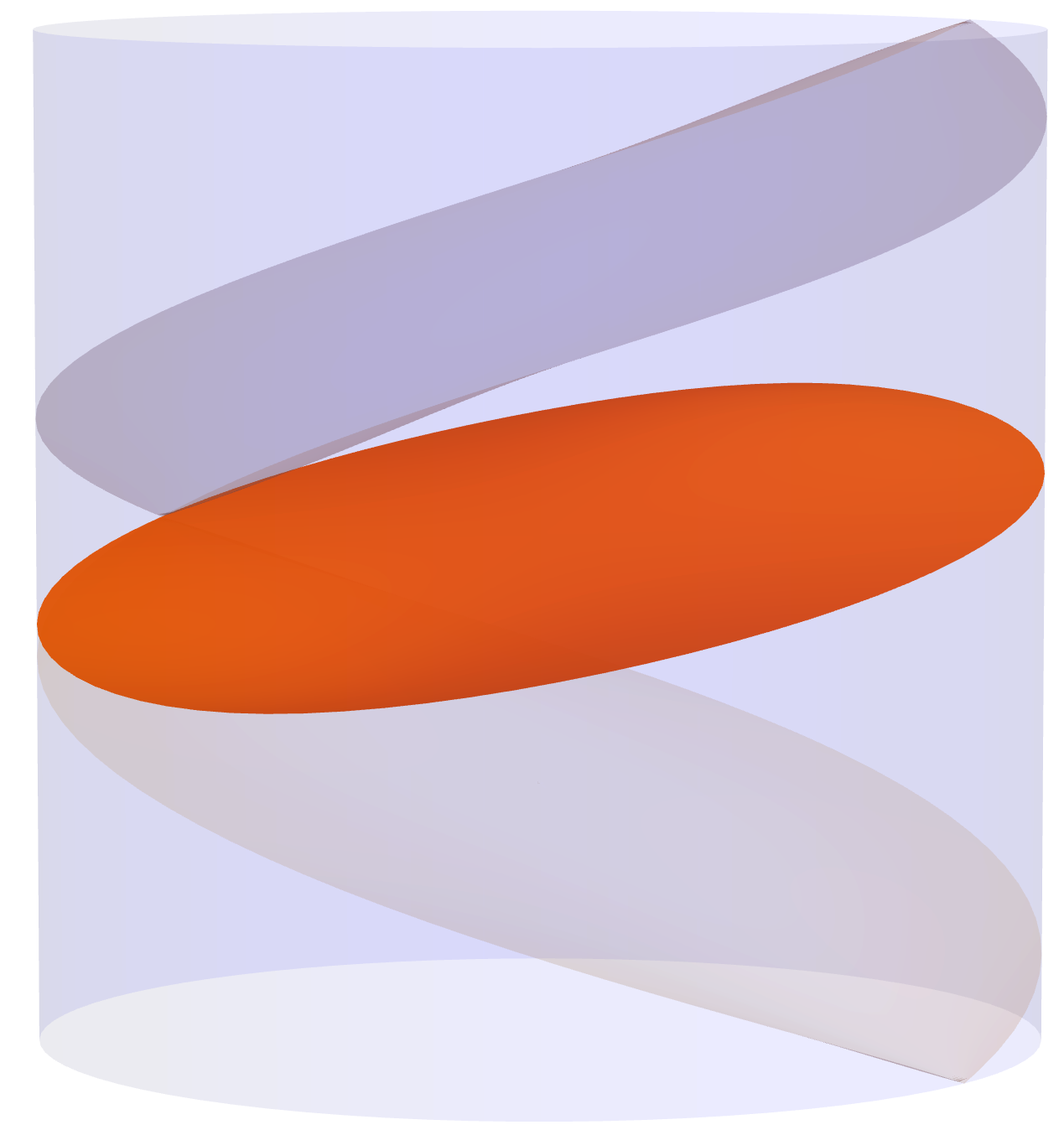}\includegraphics[width=0.65\textwidth]{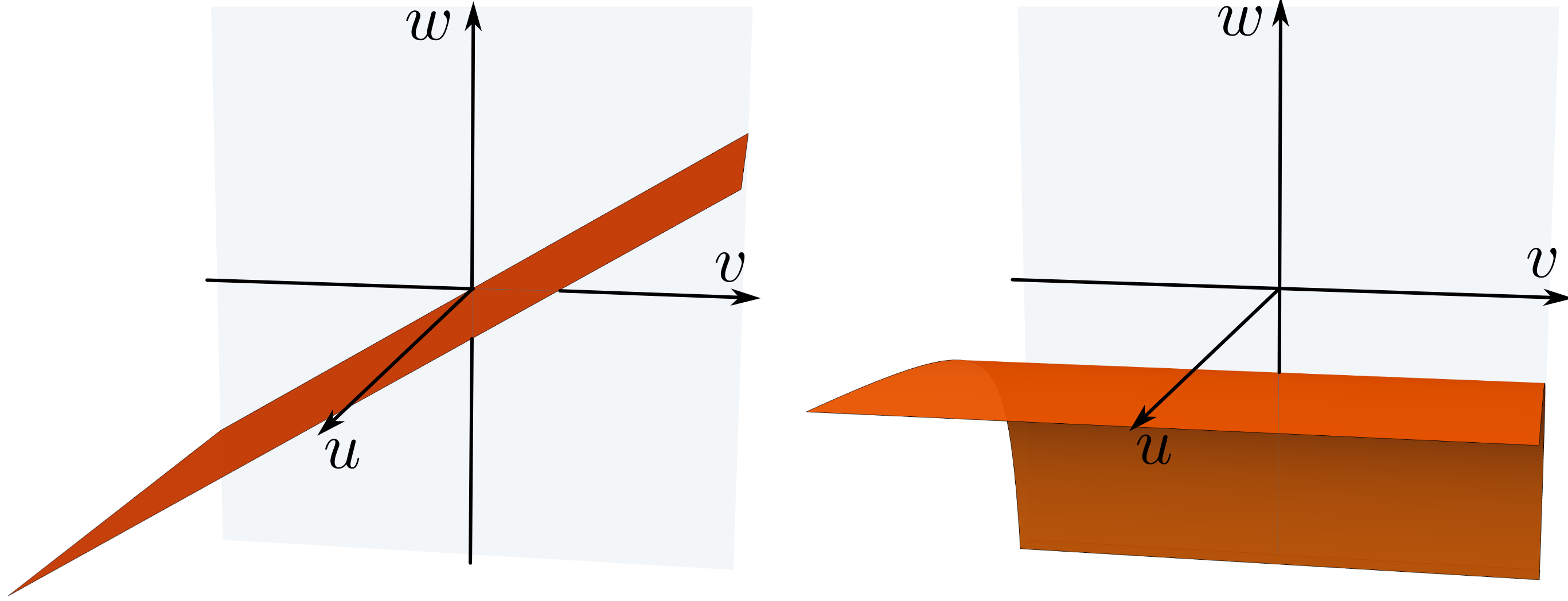}
\caption{The totally geodesic spacelike plane obtained by applying the isometry $B_t$ for $t=1$ to the slice $z=0$, depicted in the cylinder model $\Mcyl$ (left) and in the Poincaré model $\Mp$ (center), together with its minimal dual in $\Sol$ (right).}
\label{fig:geodesic-boost-duality}
\end{figure}

Although the graphs of $\widetilde f_t$ are totally geodesic, the minimal graphs given by~\eqref{eqn:geodesic-boost-dual} are totally geodesic if and only if $t=0$, since their principal curvatures are $\pm\tanh t$. Moreover, after a vertical reflection, we can assume that $t\leq0$, and the minimal graphs corresponding to different values of $t\leq0$ are not congruent.

If $b+c\neq0$, solving Equation~\eqref{eqn:geodesic-general} with respect to $w$ yields
\[\widetilde f_\pm(u,v)=\frac{d}{b+c}\pm\sqrt{u^2+\left(v+\frac{a}{b+c}\right)^2+\frac{c^2+d^2-a^2-b^2}{(b+c)^2}}.\]
Using the twin relations~\eqref{eqn:twin}, their minimal duals in $\Sol$ are given by
\[f_\pm(u,v)=\mp\frac{(b+c)v+a}{(b+c)u\sqrt{\frac{c^2+d^2-a^2-b^2}{(b+c)^2}}}.\]
By means of translations in the $v$-direction, vertical reflections and the isometries of $\Sol$ given by $(u,v,w)\mapsto(\lambda u,\lambda v,\lambda^{-1}w)$, with $\lambda>0$, all these minimal graphs are congruent to the graph of $f(u,v)=v/u$, whose principal curvatures are not constant, so it is not congruent to the graph given by~\eqref{eqn:geodesic-boost-dual}.

Examples of these graphs can be obtained by applying the isometries $S_\beta$ given in~\eqref{eqn:barbot-translation} to the totally geodesic planes described by $x_4=0$ in $\Hq$, where $\beta\in(0,\frac{\pi}{2})$. In the cylinder model, the slices $z=0$ and $z=\pi$ are mapped into the slices $z=-\beta$ and $z=\pi-\beta$, respectively. By Proposition~\ref{prop:position}, both planes intersect $\Omega$ without being entirely contained in it.

The images of these planes under $S_\beta$ are described in $\Hq$ by the equation
\[x_3\sin\beta+x_4\cos\beta=0.\]
Taking $a=b=0$, $c=\sin\beta$ and $d=\cos\beta$ in the above expressions, we deduce that their intersections with $\Omega$ are described in the Poincaré model by the entire graphs
\[\widetilde f^\pm_\beta(u,v)=\cot\beta\pm\sqrt{u^2+v^2+\frac{1}{\sin^2\beta}},\]
whose minimal duals in $\Sol$ are given, up to vertical translations, by
\[f^\pm_\beta(u,v)=\mp\frac{v\sin\beta}{u}.\]

\begin{figure}[ht]
	\centering
	\includegraphics[width=0.25\textwidth]{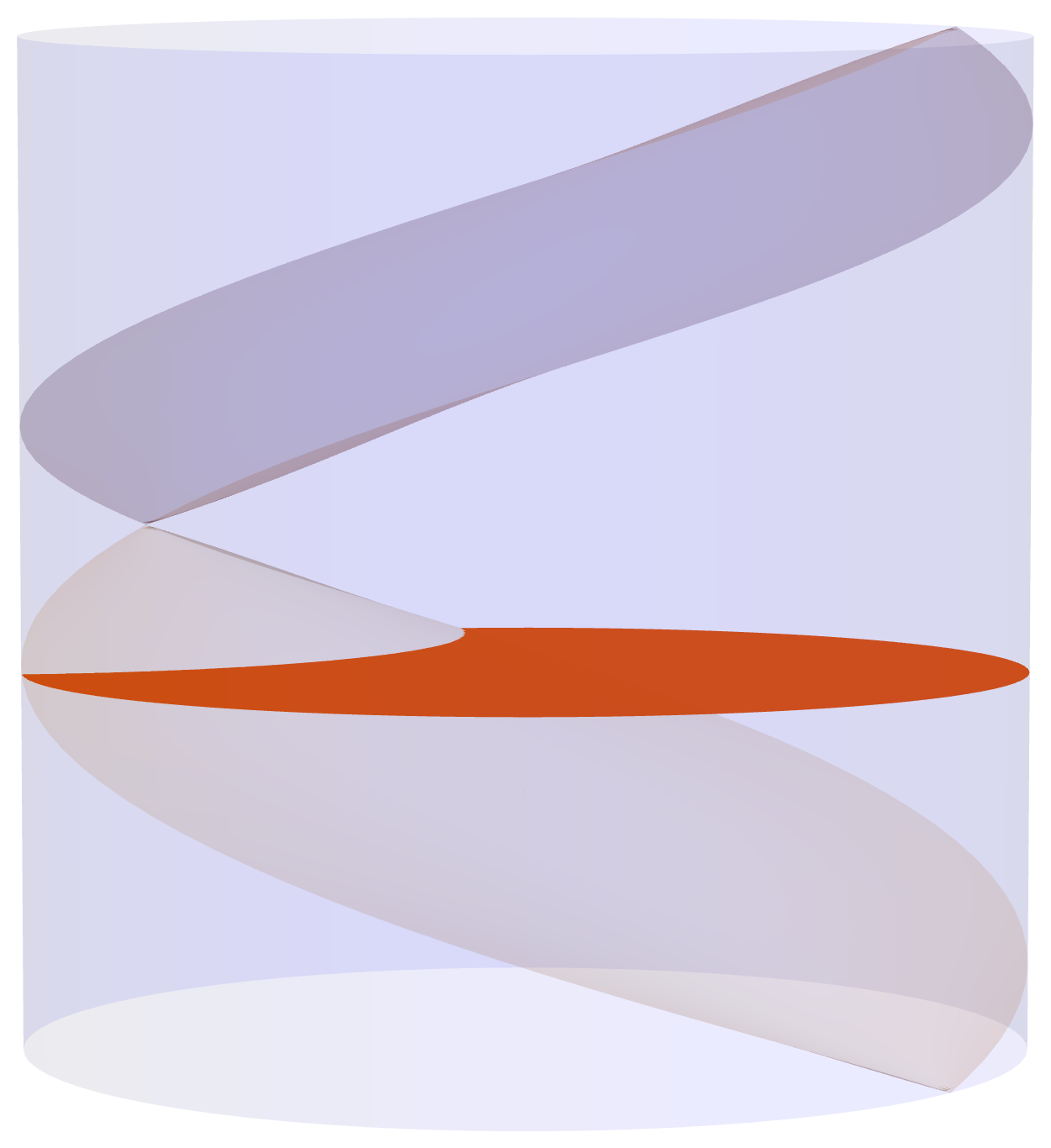}\qquad\includegraphics[width=0.6\textwidth]{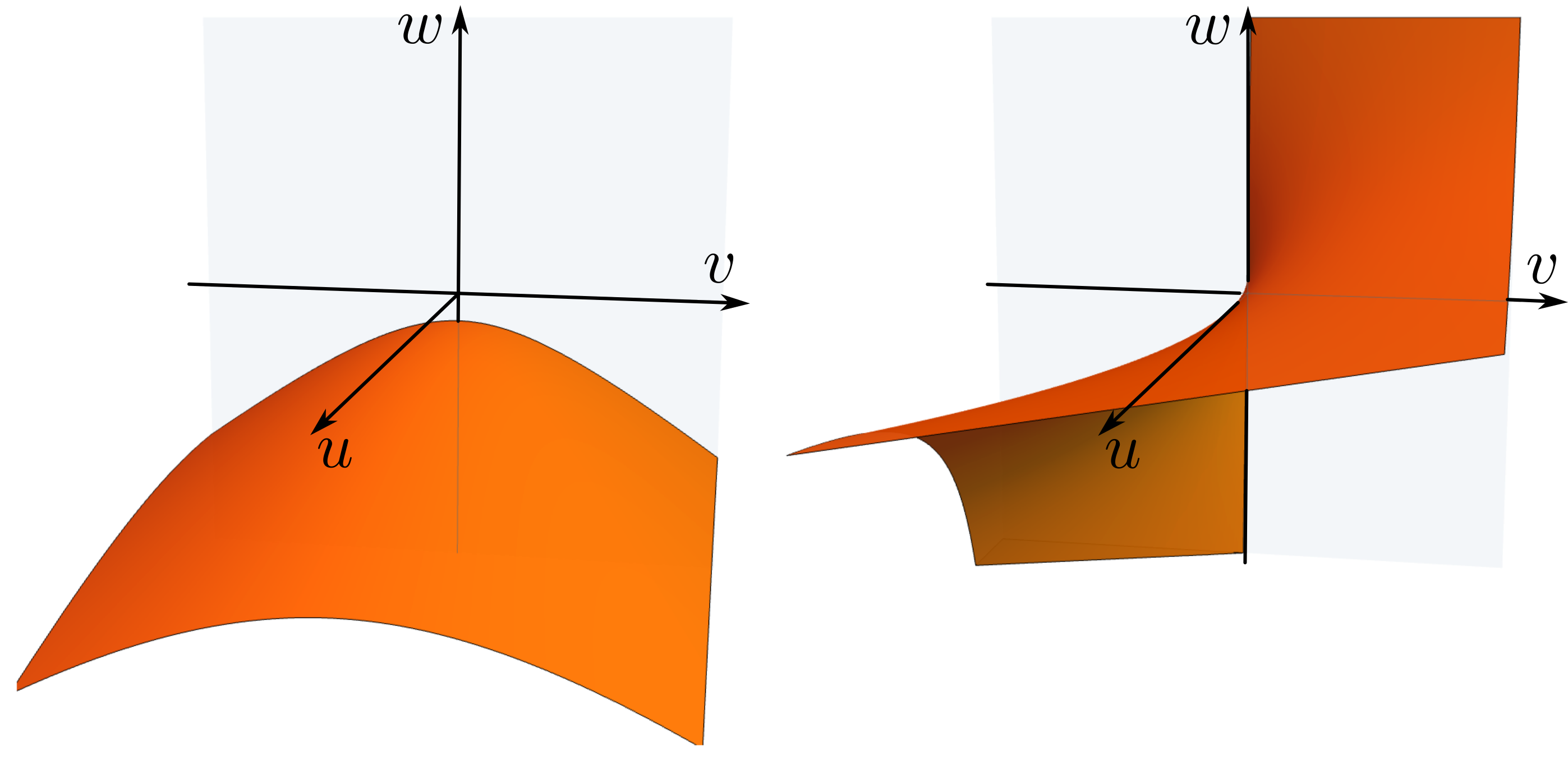}
	\caption{The intersection with $\Omega$ of the totally geodesic spacelike plane obtained by applying the isometry $S_{\pi/4}$ to the slice $z=0$, depicted in the cylinder model $\Mcyl$ (left) and in the Poincaré model $\Mp$ (center), together with its minimal dual in $\Sol$ (right).} 
	\label{fig:geodesic-translation-duality}
\end{figure}

Notice that, in contrast with the examples arising from Barbot surfaces, the asymptotic boundary of these totally geodesic planes in $\AdS$ contains no lightlike segments. Nevertheless, their minimal duals take infinite asymptotic boundary values on the two half-lines of the $v$-axis determined by the origin. Hence, the presence of lightlike segments in the asymptotic boundary of the maximal dual is not necessary for a minimal graph in $\Sol$ to attain infinite asymptotic boundary values, i.e., the converse of Lemma~\ref{lem:infinite-values} does not hold (see Figure~\ref{fig:geodesic-translation-duality}).

The above discussion yields the following classification result.
\begin{corollary}\label{coro:vanishing-differential}
	An entire minimal graph in $\Sol$ has vanishing quadratic differential $\Phi$ if and only if it is congruent to one of the hyperbolic examples
	\[	w=\frac{c}{u}\ (\text{with }c\geq0),\qquad\text{or}\qquad w=\frac{v}{u}.
	\]
\end{corollary}

\subsection{Entire minimal graphs not arising from Theorem~\ref{thm:main}}\label{sec:non-entire-maximal}

We will now construct entire minimal graphs in $\Sol$ whose maximal duals in $\Mp$ do not extend to entire maximal graphs in $\AdS$. To this end, we will consider surfaces invariant under the flows of some linear combinations of the Killing vector fields given in~\eqref{eqn:killing}.

\subsubsection{Surfaces invariant under translations.}
Let us first consider maximal graphs in $\Mp$ invariant under the flow of $X_1=\partial_v$. Such graphs are described by functions $\widetilde f(u,v)=h(u)$, so the maximal surface equation~\eqref{eqn:H-sol} reduces to
\[\frac{\df}{\df u}\left(\frac{h'}{u^2\sqrt{1-(h')^2}}\right)=0,\]
whose solutions form the one-parameter family of entire spacelike maximal graphs
\[\widetilde f_c(u,v)=c\int_1^u\frac{s^2}{\sqrt{1+c^2s^4}}\,\df s,\qquad c\in\R.\]
The twin relations~\eqref{eqn:twin} imply that their minimal duals in $\Sol$ are given, up to vertical translations, by $f_c(u,v)=-cv$.

For $c=0$, both surfaces are totally geodesic. If $c\neq0$, a direct computation shows that the Gaussian curvature of the maximal graph is $K=-1+c^2u^4$, which tends to $+\infty$ as $u\to+\infty$. Since any complete maximal surface in $\AdS$ has non-positive Gaussian curvature (see~\cite[Thm.~A.0.1]{Treb24}), the maximal graph is neither complete nor extendible to an entire maximal graph in $\AdS$.

\subsubsection{Rotational surfaces.}
\begin{figure}[ht]
	\centering
	\includegraphics[width=0.3\textwidth]{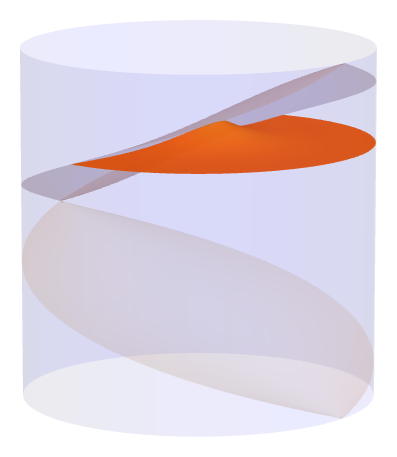}
	\caption{The intersection of the rotational maximal surface~\eqref{eqn:rotational-maximal-cylinder} with the invisible domain $\Omega$ in $\Mcyl$, which is regular since the conical singularity lies outside $\overline\Omega$.}
	\label{fig:rotational-cylinder}
\end{figure}

Let us now consider rotational maximal surfaces in $\Mcyl$, which are invariant under the flow of $\frac12(X_1+X_5)$. In the quadric model $\Hq$, this flow consists of rotations in the $x_1x_2$-plane. Introducing geodesic polar coordinates $(\rho,\theta)$ in the first factor of $\Mcyl$, its metric reads
\[\gcyl=\df\rho^2+\sinh^2\rho\,\df\theta^2-\cosh^2\rho\,\df z^2.\]
The maximal surface equation for a rotational graph $z=g(\rho)$ reduces to
\[\frac{\df}{\df\rho}\left(\frac{\sinh\rho\cosh^2\rho\,g'}{\sqrt{1-\cosh^2\rho\,(g')^2}}\right)=0.\]
By restricting to the particular integration constant $-\frac12$, we obtain
\[g'(\rho)=-\frac{1}{\cosh\rho(1+2\sinh^2\rho)}.\]
Integrating this expression and choosing a suitable vertical translation, we end up with the rotational maximal surface
\begin{equation}\label{eqn:rotational-maximal-cylinder}
	z=g(\rho)=\frac{2\pi}{3}+\arctan(\sinh\rho)-\sqrt2\arctan(\sqrt2\sinh\rho),
\end{equation}
which is spacelike for $\rho>0$ but has a conical lightlike singularity at the rotation axis, since $g'(\rho)\to-1$ as $\rho\to0$. Furthermore, since
\[g(0)=\frac{2\pi}{3}>\frac{\pi}{2},\qquad \lim_{\rho\to+\infty}g(\rho)=\left(\frac76-\frac1{\sqrt2}\right)\pi<\frac{\pi}{2},\]
the singular point lies outside $\overline\Omega$, whereas the intersection of the rotational surface with $\Omega$ separates $\Omega$ into two connected components whose closures contain $q_\infty^+$ and $q_\infty^-$, respectively. Since the rotational surface is achronal and the integral curves of $\partial_w$ in $\Mp$ join $q_\infty^-$ and $q_\infty^+$, each of these curves intersects the surface exactly once. Therefore, the intersection is an entire maximal graph in $\Mp$ (see Figure~\ref{fig:rotational-cylinder}).

The duality then yields an entire minimal graph in $\Sol$. However, by analyticity, any extension of its maximal dual to an entire maximal graph in $\AdS$ would coincide with the rotational surface~\eqref{eqn:rotational-maximal-cylinder} away from the rotation axis, which is impossible due to its isolated singularity.

\end{document}